\documentclass[12pt]{amsart}
 \usepackage[letterpaper,margin=1in]{geometry}
\usepackage{amsmath,amsfonts,amsthm,amssymb,bbm}
\usepackage{microtype}
\usepackage[hidelinks]{hyperref}
\numberwithin{equation}{section}

\usepackage{graphicx,color,dsfont}
\usepackage{enumitem}
\usepackage{relsize}

\let\div\undefined
\DeclareMathOperator{\div}{\textup{div}}

\usepackage{hyperref}

\begin{document}

\newtheorem{theorem}{Theorem}
\newtheorem{lemma}{Lemma}
\newtheorem{proposition}{Proposition}
\newtheorem{rmk}{Remark}
\newtheorem{example}{Example}
\newtheorem{exercise}{Exercise}
\newtheorem{definition}{Definition}
\newtheorem{corollary}{Corollary}
\newtheorem{notation}{Notation}
\newtheorem{claim}{Claim}

\newtheorem{dif}{Definition}

 \newtheorem{thm}{Theorem}[section]
 \newtheorem{cor}[thm]{Corollary}
 \newtheorem{lem}[thm]{Lemma}
 \newtheorem{prop}[thm]{Proposition}
 \theoremstyle{definition}
 \newtheorem{defn}[thm]{Definition}
 \theoremstyle{remark}
 \newtheorem{rem}[thm]{Remark}
 \newtheorem*{ex}{Example}
 \numberwithin{equation}{section}

\newcommand{\vertiii}[1]{{\left\vert\kern-0.25ex\left\vert\kern-0.25ex\left\vert #1
    \right\vert\kern-0.25ex\right\vert\kern-0.25ex\right\vert}}

\newcommand{\R}{{\mathbb R}}
\newcommand{\C}{{\mathbb C}}
\newcommand{\U}{{\mathcal U}}
\newcommand{\norm}[1]{\left\|#1\right\|}
\renewcommand{\(}{\left(}
\renewcommand{\)}{\right)}
\renewcommand{\[}{\left[}
\renewcommand{\]}{\right]}
\newcommand{\f}[2]{\frac{#1}{#2}}
\newcommand{\im}{i}
\newcommand{\cl}{{\mathcal L}}
\newcommand{\ck}{{\mathcal K}}

\newcommand{\al}{\alpha}
\newcommand{\vro}{\varrho}
\newcommand{\be}{\beta}
\newcommand{\wh}[1]{\widehat{#1}}
\newcommand{\ga}{\gamma}
\newcommand{\Ga}{\Gamma}
\newcommand{\de}{\delta}
\newcommand{\ben}{\beta_n}
\newcommand{\De}{\Delta}
\newcommand{\ve}{\varepsilon}
\newcommand{\ze}{\zeta}\
\newcommand{\Th}{\Theta}
\newcommand{\ka}{\kappa}
\newcommand{\la}{\lambda}
\newcommand{\laj}{\lambda_j}
\newcommand{\lak}{\lambda_k}
\newcommand{\La}{\Lambda}
\newcommand{\si}{\sigma}
\newcommand{\Si}{\Sigma}
\newcommand{\vp}{\varphi}
\newcommand{\om}{\omega}
\newcommand{\Om}{\Omega}

\newcommand{\ro}{{\mathbb R}}
\newcommand{\rn}{{\mathbb R}^n}
\newcommand{\rd}{{\mathbb R}^d}
\newcommand{\rmm}{{\mathbb R}^m}
\newcommand{\rone}{\mathbb R}
\newcommand{\rtwo}{\mathbf R^2}
\newcommand{\rthree}{\mathbf R^3}
\newcommand{\rfour}{\mathbf R^4}
\newcommand{\ronen}{{\mathbf R}^{n+1}}
\newcommand{\ku}{\mathbf u}
\newcommand{\kw}{\mathbf w}
\newcommand{\kf}{\mathbf f}
\newcommand{\kz}{\mathbf z}

\newcommand{\N}{\mathbf N}

\newcommand{\tn}{\mathbf T^n}
\newcommand{\tone}{\mathbf T^1}
\newcommand{\ttwo}{\mathbf T^2}
\newcommand{\tthree}{\mathbf T^3}
\newcommand{\tfour}{\mathbf T^4}

\newcommand{\zn}{\mathbf Z^n}
\newcommand{\zp}{\mathbf Z^+}
\newcommand{\zone}{\mathbf Z^1}
\newcommand{\zz}{\mathbf Z}
\newcommand{\ztwo}{\mathbf Z^2}
\newcommand{\zthree}{\mathbf Z^3}
\newcommand{\zfour}{\mathbf Z^4}

\newcommand{\hn}{\mathbf H^n}
\newcommand{\hone}{\mathbf H^1}
\newcommand{\htwo}{\mathbf H^2}
\newcommand{\hthree}{\mathbf H^3}
\newcommand{\hfour}{\mathbf H^4}

\newcommand{\cone}{\mathbf C^1}
\newcommand{\ctwo}{\mathbf C^2}
\newcommand{\cthree}{\mathbf C^3}
\newcommand{\cfour}{\mathbf C^4}
\newcommand{\dpr}[2]{\langle #1,#2 \rangle}

\newcommand{\sn}{\mathbf S^{n-1}}
\newcommand{\sone}{\mathbf S^1}
\newcommand{\stwo}{\mathbf S^2}
\newcommand{\sthree}{\mathbf S^3}
\newcommand{\sfour}{\mathbf S^4}

\newcommand{\lp}{L^{p}}
\newcommand{\lppr}{L^{p'}}
\newcommand{\lqq}{L^{q}}
\newcommand{\lr}{L^{r}}
\newcommand{\echi}{(1-\chi(x/M))}
\newcommand{\chip}{\chi'(x/M)}

\newcommand{\wlp}{L^{p,\infty}}
\newcommand{\wlq}{L^{q,\infty}}
\newcommand{\wlr}{L^{r,\infty}}
\newcommand{\wlo}{L^{1,\infty}}

\newcommand{\lprn}{L^{p}(\rn)}
\newcommand{\lptn}{L^{p}(\tn)}
\newcommand{\lpzn}{L^{p}(\zn)}
\newcommand{\lpcn}{L^{p}(\cn)}
\newcommand{\lphn}{L^{p}(\cn)}

\newcommand{\lprone}{L^{p}(\rone)}
\newcommand{\lptone}{L^{p}(\tone)}
\newcommand{\lpzone}{L^{p}(\zone)}
\newcommand{\lpcone}{L^{p}(\cone)}
\newcommand{\lphone}{L^{p}(\hone)}

\newcommand{\lqrn}{L^{q}(\rn)}
\newcommand{\lqtn}{L^{q}(\tn)}
\newcommand{\lqzn}{L^{q}(\zn)}
\newcommand{\lqcn}{L^{q}(\cn)}
\newcommand{\lqhn}{L^{q}(\hn)}

\newcommand{\lo}{L^{1}}
\newcommand{\lt}{L^{2}}
\newcommand{\li}{L^{\infty}}
\newcommand{\beqn}{\begin{eqnarray*}}
\newcommand{\eeqn}{\end{eqnarray*}}
\newcommand{\pplus}{P_{Ker[\cl_+]^\perp}}

\newcommand{\co}{C^{1}}
\newcommand{\ci}{C^{\infty}}
\newcommand{\coi}{C_0^{\infty}}

\newcommand{\ca}{\mathcal A}
\newcommand{\cs}{\mathcal S}
\newcommand{\cm}{\mathcal M}
\newcommand{\cf}{\mathcal F}
\newcommand{\cb}{\mathcal B}
\newcommand{\ce}{\mathcal E}
\newcommand{\cd}{\mathcal D}
\newcommand{\cn}{\mathcal N}
\newcommand{\cz}{\mathcal Z}
\newcommand{\crr}{\mathbf R}
\newcommand{\cc}{\mathcal C}
\newcommand{\ch}{\mathcal H}
\newcommand{\cq}{\mathcal Q}
\newcommand{\cp}{\mathcal P}
\newcommand{\cx}{\mathcal X}
\newcommand{\eps}{\epsilon}

\newcommand{\pv}{\textup{p.v.}\,}
\newcommand{\loc}{\textup{loc}}
\newcommand{\intl}{\int\limits}
\newcommand{\iintl}{\iint\limits}
\newcommand{\dint}{\displaystyle\int}
\newcommand{\diint}{\displaystyle\iint}
\newcommand{\dintl}{\displaystyle\intl}
\newcommand{\diintl}{\displaystyle\iintl}
\newcommand{\liml}{\lim\limits}
\newcommand{\suml}{\sum\limits}
\newcommand{\ltwo}{L^{2}}
\newcommand{\supl}{\sup\limits}
\newcommand{\df}{\displaystyle\frac}
\newcommand{\p}{\partial}
\newcommand{\Ar}{\textup{Arg}}
\newcommand{\abssigk}{\widehat{|\si_k|}}
\newcommand{\ed}{(1-\p_x^2)^{-1}}
\newcommand{\tT}{\tilde{T}}
\newcommand{\tV}{\tilde{V}}
\newcommand{\wt}{\widetilde}
\newcommand{\Qvi}{Q_{\nu,i}}
\newcommand{\sjv}{a_{j,\nu}}
\newcommand{\sj}{a_j}
\newcommand{\pvs}{P_\nu^s}
\newcommand{\pva}{P_1^s}
\newcommand{\cjk}{c_{j,k}^{m,s}}
\newcommand{\Bjsnu}{B_{j-s,\nu}}
\newcommand{\Bjs}{B_{j-s}}
\newcommand{\Ly}{\cl_+i^y}
\newcommand{\dd}[1]{\f{\partial}{\partial #1}}
\newcommand{\czz}{Calder\'on-Zygmund}
\newcommand{\chh}{\mathcal H}

\newcommand{\lbl}{\label}
\newcommand{\beq}{\begin{equation}}
\newcommand{\eeq}{\end{equation}}
\newcommand{\beqna}{\begin{eqnarray*}}
\newcommand{\eeqna}{\end{eqnarray*}}
\newcommand{\bp}{\begin{proof}}
\newcommand{\ep}{\end{proof}}
\newcommand{\bprop}{\begin{proposition}}
\newcommand{\eprop}{\end{proposition}}
\newcommand{\bt}{\begin{theorem}}
\newcommand{\et}{\end{theorem}}
\newcommand{\bex}{\begin{Example}}
\newcommand{\eex}{\end{Example}}
\newcommand{\bc}{\begin{corollary}}
\newcommand{\ec}{\end{corollary}}
\newcommand{\bcl}{\begin{claim}}
\newcommand{\ecl}{\end{claim}}
\newcommand{\bl}{\begin{lemma}}
\newcommand{\el}{\end{lemma}}
\newcommand{\dea}{(-\De)^\be}
\newcommand{\naa}{|\nabla|^\be}
\newcommand{\cj}{{\mathcal J}}
\newcommand{\ubb}{{\mathbf u}}

\title[Global stability of the rarefaction waves for a parabolic-elliptic system]{Global stability of the rarefaction waves for a parabolic-elliptic system}
\author[T. Phan]{
	Tuoc Phan}
\address[T. Phan]{Department of Mathematics, University of Tennessee, Knoxville, TN, USA.}\email{tphan2@utk.edu}

\author[A. Stefanov]{Atanas Stefanov}
\address[A. Stefanov]{Department of Mathematics, University of Alabama at Birmingham, Birmingham, AL, USA.}\email{stefanov@uab.edu}%
 


\subjclass[2020]{Primary 35K45, 35B40; Secondary 35M31, 76N15}

\thanks{T. Phan is partially supported by Simons Foundation  grant 769369, A. Stefanov is partially supported through an NSF-DMS grant  2605398.}

\keywords{Rarefaction waves, parabolic-elliptic systems, fractional Burgers equations, asymptotic stability, optimal decay rates, radiating gas dynamics}
\date{\today}
\begin{abstract} We study a parabolic-elliptic system arising in the hydrodynamics of radiating gases, with Gaussian or fractional viscosity and thermal conductivity. We consider both homoclinic solutions approaching zero and heteroclinic solutions connecting distinct far-field states. 
	We establish global regularity and prove that solutions with the prescribed far-field states converge to the corresponding rarefaction waves, or to zero in the homoclinic case. Moreover, we obtain explicit time decay rates that improve recently established  results for the Gaussian viscosity case, \cite{ZZZ}.  
	For the fractional viscosity case, we establish sharper convergence rates by applying our recent results with optimal decay estimates for rarefaction waves of the fractional Burgers equation. Our results are posed in $\rn, n \geq 1$, and we decompose the solution into a planar component, which converges to the rarefaction wave at the same rate as in one dimension, and a localized component, which decays at the rate of the corresponding linear (fractional) heat flow.
\end{abstract}


\maketitle

\section{Introduction}
\smallskip
Let us denote $\rone_+ = (0, \infty)$ and we consider the Cauchy problem for the model arising in the hydrodynamics of radiating gases
\begin{equation}
	\label{10}
	\begin{cases}
		u_t - \De u+\div (f(u))+\div(q)=0, \\
		(-\De+1)q+\nabla u=0, \\
		u(0,x)=u_0(x),
	\end{cases} \quad (t,x)\in \rone_+\times \rn.
\end{equation}
Here, the unknowns are $u: \rone_+\times \rn \to \rone$ and $q: \rone_+\times \rn \to \rn$, while $f: \rone \rightarrow \rn$ is a smooth function, with $f(0)=f'(0)=0$, usually taken to be in the form $(u^2,\ldots, u^2), (u^3, \ldots, u^3)$ or just power functions. In addition, $u_0: \rn \rightarrow \rone$ is the given initial data.  Clearly, the second equation in \eqref{10} can be  solved $q=-(-\De+1)^{-1} \nabla u$, whence  this is reduced to the Cauchy problem, for the  single scalar equation 
\begin{equation}
	\label{21} 
	\begin{cases}
		u_t - \De u -\De(-\De+1)^{-1} u+\div(f(u))=0, \quad \text{in} \quad \rone_+ \times \rn, \\
		u(0,x)=u_0(x), \quad x \in \rn. 
	\end{cases}
\end{equation}
In fact, we shall analyze more general models, driven by fractional Laplace operators, namely 
\begin{equation}
	\label{20} 
	\begin{cases}
		u_t +\La^\al u -\De(-\De+1)^{-1} u+\div(f(u))=0,  \quad \text{in} \quad \rone_+ \times \rn, \\
		u(0,x)=u_0(x), \quad x \in \rn. 
	\end{cases}
\end{equation}
where $\al\in (1, 2]$ and $\La=\sqrt{-\De}$ is well-defined via the functional calculus for positive self-adjoint operators\footnote{see also Section \ref{sec:2} below for the equivalent Fourier definition}. 

\smallskip
In this work, we restrict our attention to the problem \eqref{20} with the quadratic nonlinearity $f(u)=\frac{1}{2}(u^2, \ldots, u^2)$.  To be specific, we consider 
 \begin{equation}
 	\label{32} 
 	\begin{cases}
 		u_t +\La^\al u -\De(-\De+1)^{-1} u+ \sum_{i=1}^nu u_{x_i}=0,   \quad \text{in} \quad \rone_+ \times \rn, \\
 		u(0,x)=u_0(x), \quad x \in \rn. 
 	\end{cases}
 \end{equation}
 \noindent
Our main results are Theorems \ref{theo:1}, \ref{theo:39}, and \ref{theo:40} below. Under suitable conditions on the initial data, these theorems establish time decay rates in Lebesgue spaces for solutions to \eqref{32} as well as convergence rates toward rarefaction waves. In particular, for the Gaussian viscosity case, we obtain time decay rates that sharpen the  recent results in \cite[Theorem 1.2]{ZZZ}. In the fractional case, our time convergence rates in Theorem \ref{theo:40} to the rarefaction waves also improve those in \cite[Theorem 1.1]{KMX}. Note that except the logarithmic term, the time decay rates in Theorem \ref{theo:40} are optimal.
 
 \smallskip
Let us point out that the physical origin of \eqref{21} with $f(u)=\frac{1}{2}(u^2, \ldots, u^2)$ is the simplified Hamer model for radiating gases \cite{Hamer, KN}, in which $u$ represents a scalar perturbation of the gas state and $q$ denotes the radiative heat flux. The elliptic equation in \eqref{10} accounts for the spatially nonlocal transport of energy by radiation, while the Laplacian describes local viscous or conductive diffusion; see also \cite{CCLM}. Eliminating $q$, we obtain the radiative dissipation $-\De(1-\De)^{-1}u$ in \eqref{21}, whose Fourier symbol is $|\xi|^2/(1+|\xi|^2)$ which behaves like diffusion at low frequencies. The quadratic flux in \eqref{32} represents Burgers-type nonlinear convection. 

For $\al=2$, equation \eqref{32} reduces to \eqref{21}.  Rather than following directly from the classical radiating-gas equations, replacing the standard Laplacian with $\La^\al$ for $\alpha \in (1, 2]$ provides a phenomenological generalization grounded in models of anomalous diffusion and nonlocal transport \cite{MK-2000}.  Note also that multidimensional radiating-gas models and their long-time behavior were studied in \cite{LK-2011}.
\subsection{Homoclinics for \eqref{20}} The following theorem establishes our first main result on homoclinic solutions of \eqref{20}.
\begin{theorem} \label{theo:1} Let $u_0\in L^1(\rn)\cap L^\infty(\rn)$, $\al\in (1,2]$.  Then, \eqref{20} has a unique global solution. In addition, $u\in C^\infty((0, +\infty)\times \rn)$ and $u \in L^1(\rn)\cap L^\infty(\rn)$, with the bounds, for all $1\leq q\leq \infty$, 
	\begin{equation}
		\label{31} 
		\|u(t, \cdot)\|_{L^q(\rn)}\leq \f{C}{(1+t)^{\f{n}{\al}(1-\f{1}{q})}} \|u_0\|_{L^1(\rn)\cap L^\infty(\rn)}, \quad t>0.
	\end{equation}
Here $C=C(n,\al)>0$ is independent of $q\in[1,\infty]$.
\end{theorem}
\subsection{Heteroclinics for \eqref{20}}
\smallskip
We now discuss the situation with heteroclinic solutions. For the purposes,  suppose $u_-<u_+$ are the two final states for the system \eqref{32}, and we consider initial data $u_0$ that connects the two far-field states $u_{\pm}$:
 \begin{equation}
 	\label{33}
 \lim_{x_1\to \pm \infty} u_0(x)=u_\pm, \quad \text{for} \quad x = (x_1, x') \in \rone \times \mathbb{R}^{n-1}.
\end{equation}
Throughout the paper, we denote the Riemann step by 
\begin{equation}
	\label{step:10}
	w^R_0(x)=\begin{cases}
		u_- & x< 0, \\
		u_+ & x\geq 0.
	\end{cases}
\end{equation}
In our main results, instead of \eqref{33}, we impose an integrability conditions on the perturbation from the Riemann step $w_0^R$, that will be explicitly specified below. 
\subsubsection{Rarefaction waves for the  viscous Burgers problem}
\smallskip
We start our discussion with the one dimensional case.  For the Burgers equation 
$$
u_t+u u_x=0 \ \text{ in } \ \rone_+ \times \rone, \ \ \text{with} \quad u(0,x) =w^R_0(x)\quad x \in \rone.
$$
there is the unique entropy solution, usually referred to as the {\it rarefaction wave}, which takes the following particularly simple form 
$$
w^R(t,x)=\begin{cases}
	u_- & \f{x}{t}<u_-, \\
	\f{x}{t} & u_-\leq \f{x}{t}\leq u_+, \\
	u_+ & \f{x}{t}\geq u_+.
\end{cases} \quad (t, x) \in \rone_+ \times \rone.
$$
It is a very natural and also a well-studied problem to ask whether such waves are well approximated by the solutions of the standard viscous Burgers problem, with shock-like initial data. Specifically, 
\begin{equation}
	\label{b:10} 
		w_t-w_{xx}+ w w_x=0 \quad \text{in} \quad \rone_+ \times \rone, \ \  \text{with} \ \ 
		w(0, x) = w^R_0(x) \quad x \in \rone.
\end{equation}
  The results in this direction are classical and well-known, \cite{HN, KT}. In fact, let us summarize them herein.  
\begin{proposition} \label{prop:HN} For every $u_-<u_+$, the problem \eqref{b:10} has a unique, smooth, global in time solution $w \in C^\infty((0, \infty)\times \rone)$. Moreover, $w$ satisfies  $u_-<w(t,x)<u_+$,  and $w_x(t,x)> 0$ for all $(t,x) \in (0, \infty)\times \rone$. In addition, for every $1\leq p\leq\infty$, there is
$C=C(p,u_\pm)>0$ such that, for $t\geq1$,
\begin{align}
\label{b:201}
\|w_x(t, \cdot)\|_{L^p(\rone)}&\leq \f{C}{(1+t)^{1-\f{1}{p}}},\\
\label{b:20}
\|w_{xx}(t, \cdot)\|_{L^p(\rone)}&\leq \f{C}{(1+t)^{\f{3}{2}-\f{1}{2p}}}.
\end{align}
Also,
$$ \|w_x(t, \cdot)\|_{L^1(\rone)}=u_+-u_-, \quad  \forall \  t>0.$$
Moreover, for  $p \in (1, \infty]$,
\begin{equation} \label{b:21} 
\|w(t, \cdot)-w^R(t, \cdot)\|_{L^p(\rone)}\leq 
\f{C}{(1+t)^{\f{1}{2}\left(1-\f{1}{p}\right)}} \quad t >0.
\end{equation}
For $p=1$, there is the logarithmic bound $\|w(t,\cdot)-w^R(t,\cdot)\|_{L^1(\rone)}\leq C\ln(2+t)$, see \cite[p. 224]{KT}.
\end{proposition}

\smallskip
The following theorem states our next main result, in which we write $x = (x_1, x') \in \rone \times \mathbb{R}^{n-1}$.
\begin{theorem} \label{theo:39} 
Let $\al=2$, $n\geq 1$ and $u$ be the solution of \eqref{32}, with initial data $u_0$ satisfying 
	$$
	u_0(x)-w^R_0(x_1)\in L^1(\rn)\cap L^\infty(\rn), 
	$$
	where $w^R_0$ is the Riemann step defined in \eqref{step:10}. Then, $u$ can be decomposed as 
\begin{equation} \label{t:05}
		u(t,x)-w^R(t,x_1)=R(t,x_1)+z(t,x),  \quad x = (x_1, x') \in \rone \times \mathbb{R}^{n-1}, \ t >0,
\end{equation}
such that the following estimates hold. For all $p\in [1, \infty]$ and $t>0$, 
\begin{equation} \label{t:10} 
\|R(t, \cdot)\|_{L^p(\rone)}\leq C \f{\ln(2+t)}{ (1+t)^{\f{1}{2}(1-\f{1}{p})}} \quad \text{and} \quad \|z(t, \cdot)\|_{L^p(\rn)}\leq \f{C}{(1+t)^{\f{n}{2}(1-\f{1}{p})}}.
\end{equation}
In particular, for $n=1$,
	$$
	\|u(t, \cdot)-w^R(t,\cdot)\|_{L^p(\rone)}\leq C \f{\ln(2+t)}{ (1+t)^{\f{1}{2}(1-\f{1}{p})}}, 
	$$
	while for all $n\geq 1$, 
\begin{equation} \label{t:11} 
\|u(t, \cdot)-w^R(t,\cdot)\|_{L^\infty(\rn)}\leq C\f{\ln(2+t)}{ (1+t)^{\f{1}{2}}}, \quad \forall \ t >0.
\end{equation}
Here $C>0$ is a constant depends on $n, p, u_-,u_+$,  $M = \|u_0-w_0^R\|_{L^1(\mathbb R^n)}$, and  $\|u_0-w_0^R\|_{L^\infty(\mathbb R^n)}$.
\end{theorem}

\smallskip
\noindent {\bf Remark:} Note that for $n\geq 2$ and $p<\infty$, the function $x \mapsto u(t,x)-w^R(t,x_1)$ is not in $L^p(\rn)$, as its planar component $R(t,x_1)$ does not decay in the directions $x' =(x_2, \ldots, x_n) \in \mathbb{R}^{n-1}$, where $x = (x_1, x') \in \rone \times \mathbb{R}^{n-1}$. This is why the result is formulated in terms of the decomposition \eqref{t:05}. The estimate \eqref{t:11} improves upon the results in \cite[Theorem 1.2]{ZZZ}, which state  
$$
\|u(t, \cdot)-w^R(t,\cdot)\|_{L^\infty(\rn)}\leq 
C\f{(\ln(2+t))^3}{(1+t)^{\f{1}{2}}}. 
$$  

\subsubsection{Rarefaction waves for the  Burgers problem with fractional viscosity}

\smallskip
Since we are also interested in the fractional case, we present the relevant results next. We start with the results from \cite[Theorem 1.1]{KMX}. 
\begin{proposition}[Theorem 1.1, \cite{KMX}]\label{theo:23}  Let $\al\in (1,2)$ and consider 
\begin{equation} \label{90}
\begin{cases}
w_t + \La^\al w+ w w_x=0 \\
w(0,x)=w_0(x)
\end{cases}, \quad t\geq 0, \ x\in \rone
\end{equation}
	where $w_0$ is of bounded variation on $\rone$ \textup{(}i.e. $w_0'=\mu\in \cm(\rone)$\textup{)}, and 
	\begin{equation}
		\label{110} 
		w_0 -u_-\in L^1(-\infty, 0) \quad \text{and} \quad \ w_0-u_+\in L^1(0, \infty).
	\end{equation}
Then, \eqref{90} has unique solution 
$w\in C^\infty((0, +\infty)\times \rone)$, which satisfies 
\begin{equation}
	\label{92}
	\|w(t, \cdot)-w^R(t,\cdot)\|_{L^p(\rone)}\leq 
	C_p \f{\ln(2+t)}{(1+t)^{\f{(\al-1)-\f{3-\al}{p}}{2}}}. 
\end{equation}
for all $p\in (\f{3-\al}{\al-1}, +\infty]$. 

\smallskip
Moreover, if $\mu=w_0'\geq 0$ is a non-negative  measure, then 
\begin{itemize}
\item $w_x(t,x)\geq 0$
\item For every $p\in [1, +\infty]$, there is $C=C(p, u_0)$, so that 
	 \begin{equation}
	 	\label{94}
	 	\|w_x(t, \cdot)\|_{L^p(\rone)}\leq 
	 	\f{C}{(1+t)^{1-\f{1}{p}}}, \quad t \geq 1.
	 \end{equation}
\end{itemize}
	\end{proposition}
\smallskip
\noindent
{\bf Remark:} 
\begin{itemize}
\item  In the estimate \eqref{92}, the power decay rate is sharp for $\al=2$, but it is not sharp for $\al\in (1,2)$. In fact, it is improved to the optimal algebraic rate in Theorem \ref{theo:PS} below. On the other hand, it is not clear whether the  logarithmic  term is present. For context, Proposition \ref{prop:HN} claims that in the Gaussian case $\al=2$, the statement holds without the logarithmic correction. 
	\item The requirement \eqref{110} may be stated as follows
	\begin{equation*}
		w_0- w_0^R\in L^1(\rone). 
	\end{equation*}
\end{itemize}
 
\smallskip
The estimate \eqref{92} has been recently improved in \cite{PS2}, both in terms of the algebraic decay rate and in terms of the range of the exponents $p$, under considerably weaker assumptions on the initial data. 

In order to state the precise result, we introduce the critical exponent 
\begin{equation} \label{q-c.def}
q_c=\f{1}{\al-1}>1,
\end{equation}
which is dictated by the scaling invariance $w\to \la^{\al-1} w(\la^\al t, \la x)$ of \eqref{90}. For $q\in (1, \infty)$, we use the weak-Lorentz quasi-norm 
\begin{equation}
	\label{lor:10}
	\|f\|_{L^{q,\infty}(\rone)}=\sup_{\la>0} \la \left|\{x\in \rone: |f(x)|>\la\}\right|^{\f{1}{q}}.
\end{equation}
\smallskip
\begin{theorem}[Theorem 1.1, \cite{PS2}] \label{theo:PS} Let $\al\in (1,2)$, $u_-<u_+$ and $p\in (q_c, \infty]$. Assume that $w_0\in L^\infty(\rone)$ satisfies 
	$$
	w_0-w^R_0\in L^p(\rone)\cap L^{q_c,\infty}(\rone).
	$$
Then, the unique bounded solution $w$ of \eqref{90} satisfies 
	\begin{equation}
		\label{96}
		\|w(t, \cdot)-w^R(t,\cdot)\|_{L^p(\rone)}\leq 
		C_p \f{\ln(2+t)}{(1+t)^{\f{\al-1-\f{1}{p}}{\al}}}, \quad t\geq 0,
	\end{equation}
	where 
	$$
	C_p=C\left(1+\|w_0-w^R_0\|_{L^p(\rone)}+\|w_0-w^R_0\|_{L^{q_c,\infty}(\rone)}\right), 
	$$
	and $C=C(\al, p, u_-, u_+)$. If \eqref{96} is restricted to $t\geq 1$, the term $\|w_0-w^R_0\|_{L^p(\rone)}$ in $C_p$ may be omitted. 
\end{theorem}
\smallskip
\noindent {\bf Remark:} Let us explain why Theorem \ref{theo:PS} is an improvement over Proposition \ref{theo:23}. First, the assumptions on the initial data are weaker. Indeed, any $w_0$ satisfying the assumptions of Proposition \ref{theo:23} is bounded (as a function of bounded variation) and
$$
w_0-w^R_0\in L^1(\rone)\cap L^\infty(\rone)\subset L^p(\rone)\cap L^{q_c,\infty}(\rone), \ \ \textup{for all} \ \ p\geq q_c.
$$
On the other hand, Theorem \ref{theo:PS} requires neither bounded variation, nor integrability of the perturbation. For example, tails of order $(1+|x|)^{-(\al-1)}$ are allowed, which belong to $L^{q_c,\infty}(\rone)$, but not to $L^{q_c}(\rone)$ or $L^1(\rone)$. 

\smallskip
Second, the range of $p$ is larger, since $q_c=\f{1}{\al-1}<\f{3-\al}{\al-1}$. Third, the algebraic decay rate in \eqref{96} is better than the one in \eqref{92}, since 
$$
\f{\al-1-\f{1}{p}}{\al}-\f{1}{2}\left(\al-1-\f{3-\al}{p}\right)=\f{(2-\al)(\al-1)\left(1+\f{1}{p}\right)}{2\al}>0.
$$
Finally, the algebraic decay rate in \eqref{96} is optimal. More precisely, it is shown in \cite[Remark 1.2]{PS2} that for $u_-=-1$, $u_+=0$ and the exact Riemann data $w_0=w^R_0$, the solution of \eqref{90} satisfies, for every $p\in [1, \infty]$ and some $c>0$, 
$$
\|w(t, \cdot)-w^R(t,\cdot)\|_{L^p(\rone)}\geq c\, t^{-\f{\al-1-\f{1}{p}}{\al}}, \quad t\geq 1. 
$$
This holds for all $\al\in (1,2]$. Thus, the algebraic exponent in \eqref{96} cannot be increased, and the convergence fails in general for $p\in [1, q_c]$. For $\al=2$, we have $q_c=1$ and the exponent in \eqref{96} is nothing but $\f{1}{2}\left(1-\f{1}{p}\right)$, which matches \eqref{b:21}. The necessity of the logarithmic factor in \eqref{96} remains open. 

\smallskip
In the sequel, $w$ always denotes the solution of \eqref{90} with exact Riemann data $w_0=w^R_0$. In this case, $w_0-w^R_0=0$, so that \eqref{96} reads 
\begin{equation}
	\label{97}
	\|w(t, \cdot)-w^R(t,\cdot)\|_{L^p(\rone)}\leq 
	C (1+t)^{-\f{\al-1-\f{1}{p}}{\al}} \left[1+\ln(2+t)\right], \quad p\in (q_c, \infty], 
\end{equation}
with $C=C(\al, p, u_-, u_+)$. In addition, $w_0'=(u_+-u_-)\de_0\geq 0$ and \eqref{110} trivially holds, whence by Proposition \ref{theo:23}, $w_x\geq 0$ and \eqref{94} holds as well.

\subsubsection{Stability of the rarefaction plane waves of \eqref{20}} Note again that we write the spatial variable as $x = (x_1, x') \in \rone \times \mathbb{R}^{n-1}$. Our main result in this direction is the following. 


\begin{theorem} \label{theo:40}  Let $\al\in (1,2]$, $n\geq 1$ and $q_c=\f{1}{\al-1}$. We assume that 
	$$
	u_0(x)-w^R_0(x_1)\in L^1(\rn)\cap L^\infty(\rn).
	$$	
Then, the problem \eqref{32} has a unique, global, smooth solution $u$, which can be decomposed as 
	\begin{equation}
		\label{l:05}
		u(t,x)-w^R(t,x_1)=R(t,x_1)+z(t,x), \quad x = (x_1, x') \in \rone \times \mathbb{R}^{n-1}, \ t >0,
\end{equation}
where for all $p\in (q_c, \infty]$, 
	\begin{equation}
		\label{l:10} 
		\|R(t, \cdot)\|_{L^p(\rone)}\leq 
		C (1+t)^{-\f{\al-1-\f{1}{p}}{\al}} \left[1+\ln(2+t)\right],
\end{equation}
and for all $p\in [1, \infty]$, 
	\begin{equation}
		\label{l:11} 
		\|z(t, \cdot)\|_{L^p(\rn)}\leq 
		C  (1+t)^{-\f{n}{\al}\left(1-\f{1}{p}\right)}, \ \forall \ t >0.
	\end{equation}
In particular, for $n=1$ and $p\in (q_c, \infty]$, 
$$
\|u(t, \cdot)-w^R(t,\cdot)\|_{L^p(\rone)}\leq C (1+t)^{-\f{\al-1-\f{1}{p}}{\al}} \left[1+\ln(2+t)\right], 
$$
while for every $n\geq 1$, 
\begin{equation}\label{l:12} 
\|u(t, \cdot)-w^R(t,\cdot)\|_{L^\infty(\rn)}\leq C(1+t)^{-\f{\al-1}{\al}} \left[1+\ln(2+t)\right], \quad \forall \ t >0.
\end{equation}
Here, the constant $C>0$ depends on $n, p, \alpha,u-,u_+$, $\|u_0-w_0^R\|_{L^1(\mathbb R^n)}$, and $\|u_0-w_0^R\|_{L^\infty(\mathbb R^n)}$.
\end{theorem}
\smallskip
\noindent {\bf Remark:} For $\al=2$, we have $q_c=1$ and Theorem \ref{theo:40} recovers Theorem \ref{theo:39}, except for the endpoint $p=1$ in \eqref{t:10}. The planar component $R$ decays at exactly the same rate as $w-w^R$ in \eqref{97}, for the one dimensional fractional Burgers model. In view of the lower bound in the Remark after Theorem \ref{theo:PS}, this rate is optimal for the fractional Burgers model. We conjecture that it is optimal for \eqref{32} as well, but we do not have a proof of this. Note that the localized component $z$ decays at a faster rate (for $\al=2$ and $n=1$, at the same algebraic rate), namely the rate of the linear fractional heat flow $e^{-t\La^\al}$ on $\rn$.

\section{Preliminaries}
\label{sec:2}
\smallskip
We use the following formula for the Fourier transform and its inverse 
$$
\hat{f}(\xi)=\int_{\rn} f(x) e^{-2\pi i \dpr{x}{\xi}} dx, \ \  f(x) =\int_{\rn} \hat{f}(\xi) e^{2\pi i \dpr{x}{\xi}} d\xi. 
$$
The Laplacian has the following representation for Schwartz functions, $\widehat{-\De f}(\xi)=4\pi^2 |\xi|^2 \hat{f}(\xi)$, and more generally 
$$
\widehat{\La^\al f}(\xi)=(2\pi |\xi|)^\al \hat{f}(\xi).
$$
The homogeneous Sobolev spaces may be defined via the norms 
$$
\|f\|_{\dot{H}^s}=\|\La^s f\|_{L^2(\rn)}. 
$$
Henceforth, $\|\cdot\|$ denotes the $L^2(\rn)$ norm.
\subsection{Coercivity of $\La^\al$ in $L^p(\rn)$ spaces}
\smallskip
A useful lemma is as follows, see for example  \cite[Lemma 2.3]{KMX} and also in \cite[Theorem 2.1]{LS}. 
\begin{lemma}
	\label{le:104}
\smallskip
	Let $\al\in (0,2]$. For every $p>1$ and every $f\in L^p(\rn):  \La^\al f \in L^p(\rn)$, the function $|f|^{\f{p}{2}}$ belongs to $\dot{H}^{\f{\al}{2}}(\rn)$. In addition, there is the estimate 
	\begin{equation}
		\label{79}
			\int_{\rn} (\La^\al f) |f|^{p-2} f dx\geq \f{4(p-1)}{p^2} \int_{\rn} |\La^{\f{\al}{2}} |f|^{\f{p}{2}}|^2 dx. 
	\end{equation}
\end{lemma}


\subsection{Nash's type estimates}

\smallskip
We will  use the following Gagliardo-Nirenberg bound \footnote{also known as Nash's inequality, see  \cite[Lemma 2.2]{KMX}.}. 
For $n\geq 1$ and $\al\in(0,2]$, there is $C=C(n,\al)>0$ such that
\begin{equation}
	\label{25} 
	\|f\|_{L^2(\rn)}\leq C \|\La^{\f{\al}{2}} f\|_{L^2(\rn)}^{\f{n}{n+\al}} \|f\|_{L^1(\rn)}^{\f{\al}{n+\al}}, \quad \forall \  f \ \in \ L^1(\rn)\cap \dot{H}^{\alpha/2}(\rn).
\end{equation}
We  need  more general Nash type estimates. 
\begin{proposition} \label{prop:nash}  Let $\mu>\f{1}{2}$, $p \in [1, \infty]$. There is $C=C(p,\mu)>0$ such that
	\begin{equation}
		\label{eq:nash}
		\|f\|_{L^p(\rone)}\leq C \|\La^\mu f\|_{L^2(\rone)}^{\theta} \|f\|_{L^1(\rone)}^{1-\theta},  \quad \forall \ f \in \ L^1(\rone)\cap \dot{H}^\mu(\rone),
	\end{equation}
where 
$$
\theta =  \f{2(p-1)}{(2\mu+1)p}. 
$$
Next, let $p\in [2, \infty)$, $\al\in (0,2]$ and $\si=\f{p-2}{p-1}$, so that $1-\si=\f{1}{p-1}$. There is $C=C(n,p,\al)>0$ such that
		\begin{equation}
		\label{z75} 
		\|Z\|_{L^p(\rn)}^p\leq C  \|\La^{\f{\al}{2}}(|Z|^{\f{p}{2}})\|_{L^2(\rn)}^{\f{2n}{n+\al(1-\si)}} 
		\|Z\|_{L^1(\rn)}^{\f{p\al(1-\si)}{n+\al(1-\si)}}.
	\end{equation}
In addition, for $q>4$ and $\si=\f{q-4}{q-2}$, there is $C=C(n,q,\al)>0$ such that
	\begin{equation}
	\label{z76} 
	\|U\|_{L^q(\rn)}^q\leq  C \|\La^{\f{\al}{2}}(|U|^{\f{q}{2}})\|_{L^2(\rn)}^{\f{2n}{n+\al(1-\si)}} 
	\|U\|_{L^2(\rn)}^{\f{q\al(1-\si)}{n+\al(1-\si)}}.
\end{equation}

\end{proposition}
\smallskip
In fact, we have the following, even more general Nash estimates whose proof is given in Appendix \ref{Append-Nash}. 
\begin{proposition} \label{moreNash} Let  $1 \leq p \leq \infty$, $n\geq 1$, $\mu>\max\Big\{0, n\big(\f{1}{2}-\f{1}{p}\big)\Big\}$, and  
	\begin{equation}
		\label{z:19}
		a = \frac{2n\!\left(1 - \tfrac{1}{p}\right)}{2\mu + n} \in (0,1).
	\end{equation}
There is $C=C(n,p,\mu)>0$ such that
\begin{equation} \label{1000} 
\norm{f}_{L^p(\R^n)} \leq C\, \norm{\Lambda^\mu f}_{L^2(\rn)}^{a}\, \norm{f}_{L^1(\rn)}^{1-a},\quad  \forall\ f\in L^1(\rn)\cap\dot H^\mu(\rn).
	\end{equation}
\end{proposition}
\smallskip
\noindent
{\bf Remarks:} 
\begin{itemize}
	\item The formula \eqref{z:19} for $a$, so that \eqref{1000} holds,   is a necessary scaling condition. 
	\item The necessary condition   $\mu>n\left(\f{1}{2}-\f{1}{p}\right)$  is automatically satisfied for $n=1$, $\mu>\f{1}{2}$. 
	\item The condition $a \in (0,1)$ always holds for $p=2$, as long as $\mu>0$. 
 Note that \eqref{25} is obtained from \eqref{1000} by taking $\mu=\f{\al}{2}, p=2$. 
\end{itemize}


\smallskip
We note that \eqref{25} follows from \eqref{1000}. We now provide the proof of Proposition \ref{prop:nash}.
\begin{proof} 
The inequality \eqref{eq:nash} follows from \eqref{1000}. We only need to prove \eqref{z75} and \eqref{z76} by applying \eqref{25}. Indeed, apply \eqref{25} to $f=|Z|^{\f{p}{2}}$. Since $\|f\|_{L^1(\rn)}=\|Z\|_{L^{\f{p}{2}}(\rn)}^{\f{p}{2}}$, we get 
\begin{align*}
\|Z\|_{L^p(\rn)}^p & \leq C\|\La^{\f{\al}{2}}(|Z|^{\f{p}{2}})\|_{L^2(\rn)}^{\f{2n}{n+\al}} \|Z\|_{L^{\f{p}{2}}(\rn)}^{\f{p\al}{n+\al}}\\
& \leq C\|\La^{\f{\al}{2}}(|Z|^{\f{p}{2}})\|_{L^2(\rn)}^{\f{2n}{n+\al}} \|Z\|_{L^p(\rn)}^{\f{p\al\si}{n+\al}}\|Z\|_{L^1(\rn)}^{\f{p\al(1-\si)}{n+\al}},
\end{align*}
where we have used H\"older's inequality $\|Z\|_{L^{\f{p}{2}}(\rn)}\leq \|Z\|_{L^p(\rn)}^\si \|Z\|_{L^1(\rn)}^{1-\si}$. Solving for $\|Z\|_{L^p(\rn)}^p$ yields \eqref{z75}. The proof of \eqref{z76} is the same, with $\|U\|_{L^{\f{q}{2}}(\rn)}\leq \|U\|_{L^q(\rn)}^\si\|U\|_{L^2(\rn)}^{1-\si}$. Note that the power of $\|\La^{\f{\al}{2}}(|Z|^{\f{p}{2}})\|_{L^2(\rn)}$ in \eqref{z75} is strictly less than $2$, which is all that is used in the applications below, together with Young's inequality.
\end{proof}
\smallskip
The $L^p(\rn)$ bounds obtained from \eqref{z75} carry constants, which grow too fast in $p$ (roughly like $p^{\f{np}{\al}}$) to allow for a direct limit $p\to \infty$. For the $L^\infty(\rn)$ bounds, we use instead the following iteration lemma of Alikakos-Moser type, see \cite{Al, Mo}.
\begin{lemma} \label{le:iter}
Let $n\geq 1$, $\al\in (0,2]$, $\ga> 0$, $m\geq 0$ and $E(\tau)=(1+\tau)^m e^{-\ga\tau}$. Let $F(\tau, y)$ be a sufficiently smooth and decaying function on $\rone_+\times \rn$, which satisfies
\begin{equation} \label{it:10}
		\p_\tau\|F(\tau, \cdot)\|_{L^p(\rn)}^p+\f{4(p-1)}{p}\|\La^{\f{\al}{2}}(|F|^{\f{p}{2}})\|_{L^2(\rn)}^2\leq p\, g(\tau)\|F(\tau, \cdot)\|_{L^p(\rn)}^{p-1}, 
	\end{equation}
for all $\tau >0$, $p=2^k$, $k\geq 1$ and $g(\tau) = g_p(\tau) \geq 0$. Assume that there exists $C_0>0$, independent of
$p$ and $\tau$, such that
$$
g_p(\tau)\le C_0 E(\tau),\quad
\|F(\tau,\cdot)\|_{L^1(\rn)}\le C_0 E(\tau),
\quad \text{and} \quad
\|F(0,\cdot)\|_{L^\infty(\rn)}\le C_0,$$
for all $\tau\ge 0$ and $p=2^k$, $k\ge 1$.
Then
$$
\|F(\tau,\cdot)\|_{L^\infty(\rn)}
\le C C_0 E(\tau), \quad \forall \ \tau\geq 0,
$$
where $C=C(n,\alpha,\gamma)>0$.
\end{lemma}
\begin{proof} Let $p_k=2^k$ and $X_k(\tau)=\|F(\tau,\cdot)\|_{L^{p_k}(\rn)}$. By \eqref{25} applied to $|F|^{\f{p_k}{2}}$, whose $L^1(\rn)$ norm is $X_{k-1}^{\f{p_k}{2}}$, we have $\|\La^{\f{\al}{2}}(|F|^{\f{p_k}{2}})\|_{L^2(\rn)}^2\geq c_0 X_k^{p_k\f{n+\al}{n}} X_{k-1}^{-\f{\al p_k}{n}}$ with $c_0 = c_0(n, \alpha)>0$. Dividing \eqref{it:10} by $p_k X_k^{p_k-1}$ and using $\f{4(p-1)}{p}\geq 2$, we obtain, with $c=2c_0$, 
\begin{equation} \label{X-k.inq}
	X_k'\leq C_0E-\f{c}{p_k} X_k\left(\f{X_k}{X_{k-1}}\right)^{\f{\al p_k}{n}}, \quad \forall\  k \in \mathbb{N}. 
\end{equation}
Set $A_0=C_0$, $\theta_k=\max\left(1, \f{(\ga+1) p_k}{c}\right)^{\f{n}{\al p_k}} \geq 1$ and $A_k=\theta_k A_{k-1}$.  Note that the constant $c>0$ is independent on $k$. We claim that 
\begin{equation} \label{claim-M}
 X_k\leq A_k E, \quad \forall \  k \in \mathbb{N}.
\end{equation} 
We prove this claim by induction on $k$. For $k=0$, this is an assumption. Assume the claim holds for $k-1$ with some $k\geq 1$.  Let $Y(\tau)=A_kE(\tau)$. Since $A_k\geq C_0$,
$E'\geq-\ga E$, and
\begin{equation*} 
\frac{c}{p_k}\theta_k^{\frac{\al p_k}{n}}\geq\ga+1,
\end{equation*}
it follows from \eqref{X-k.inq} that, on the set $\{X_k>Y\}$, 
$$
X_k'
\leq C_0E-\frac{c}{p_k}\theta_k^{\frac{\al p_k}{n}}Y \leq \left(\frac{C_0}{A_k}-(\ga+1)\right)Y
\leq-\ga Y\leq Y'.
$$
Consequently,
$$
\frac{d}{d\tau}(X_k-Y)_+\leq 0
\quad\text{for a.e. }\tau>0.
$$
Here, $a_+ = \max\{a, 0\}$ for any number $a$. Since $X_k(0)\leq C_0\leq A_k=Y(0)$,
integrating the last differential inequality, we obtain
$X_k(\tau)\leq Y(\tau)=A_kE(\tau)$ for all $\tau\geq0$. The claim \eqref{claim-M} is proved.
	
\smallskip
Now, note that $\sup_k A_k=C_0\prod_{k\geq 1}\theta_k<\infty$, since 
$$
\sum_k \f{n}{\al 2^k}\ln\left(\f{(\ga+1)2^k}{c}\right)<\infty.
$$
Then, by letting $k\to\infty$ in \eqref{claim-M}, we obtain 
$$\|F(\tau, \cdot)\|_{L^\infty(\rn)}\leq E(\tau) \sup_k A_k  \leq CC_0 E(\tau), \quad \forall \ \tau\geq 0.$$  
The proof is completed.
\end{proof}
\section{Proof of Theorem \ref{theo:1}} \label{sec:3}
We provide the proof of Theorem \ref{theo:1} in this section. We note that the global existence and uniqueness for \eqref{20} follow from the standard mild-solution argument for $\al>1$ and the $L^\infty(\rn)$ comparison principle. Indeed, the resolvent $(1-\De)^{-1}$ is a positive convolution operator with mass one. As such, the radiative dissipation $-\De(1-\De)^{-1}$ preserves the maximum principle; see also \cite[Section 2.1]{PS2} for similar result the fractional Burgers equation.

\smallskip
We use self-similar variables adapted to the fractional diffusion scale to prove the assertion \eqref{31} in Theorem \ref{theo:1}. We note that such changes of variables are classical in the study of long-time asymptotics for dissipative equations; see, for example, \cite{GW} for the Navier--Stokes equations. Let us define
\begin{equation} \label{scaled-variable}
u(t,x)=U\left(\ln(1+t), \f{x}{(1+t)^{\f{1}{\al}}}\right),  \quad t \in \rone_+, \ x \in \rn.
\end{equation}
We will make use of  the new variables as follows
$$
e^\tau=1+t\ \text{and} \ y=\f{x}{(1+t)^{\f{1}{\al}}}, 
$$
so that $u(t,x)=U(\tau, y)$. 
We record  the formulas 
\begin{eqnarray*}
	u_t &=& \f{U_\tau}{1+t}-\f{1}{\al (1+t)} \f{x}{(1+t)^{\f{1}{\al}}} \cdot \nabla_y U=e^{-\tau}  \left(U_\tau - \f{1}{\al} y\cdot \nabla_y U\right),\\
	\La_x^\al u &=& e^{-\tau} \La_y^\al U,\\
	-\De(-\De+1)^{-1} u &=& e^{-2\f{\tau}{\al}} (-\De_y)(-\De_y e^{-\f{2\tau}{\al}} +1)^{-1} U, \quad \text{and}\\
	\div(f(u)) &=& e^{-\f{\tau}{\al}} \div_y(f(U)).
\end{eqnarray*}
Note that the problem \eqref{20} transforms into the following problem for $U:\rone_+\times \rn\to \rone$, 
\begin{equation} \label{30} 
\begin{cases}
U_\tau +\La^\al  U- \f{1}{\al} y\cdot \nabla_y U + 
		e^{(1-\f{2}{\al})\tau }(-\De_y)(-\De_y e^{-\f{2\tau}{\al}} +1)^{-1} U \\
\qquad \qquad \qquad  \qquad +e^{(1-\f{1}{\al})\tau } \div(f(U))=0  \quad \text{in} \quad \rone_+ \times \rn, \\
U(0,y)=u_0(y), \quad y \in \rn.
	\end{cases}
\end{equation}

\smallskip \noindent
The proof of \eqref{31} is splited into the case $p =1$ and $p \in (1, \infty]$.
\subsection{$L^1(\rn)$ bounds }
\smallskip
We prove energy estimate for \eqref{30}, by taking dot product in $L^2(\rn)$ of the equation of $U$ with $|U|^{q-2} U$, where  $q\in (1,2)$.  Since  $\dpr{\div(f(U))}{|U|^{q-2} U}=0$, while by \eqref{79}, 
\begin{eqnarray*}
& & 	\dpr{\La^\al  U}{|U|^{q-2}U}\geq  \f{4(q-1)}{q^2}\int_{\rn} |\La^{\f{\al}{2}}  |U|^{\f{q}{2}}|^2 dy \geq 0, \\
& & -\f{1}{\al}\dpr{y\cdot \nabla_y U }{|U|^{q-2}U}=\f{n}{\al q} \int_{\rn} |U|^q dy,
\end{eqnarray*}
we have 
\begin{align*}
& \f{1}{q}\p_\tau\int_{\rn} |U(\tau, y)|^q dy  \\
& \quad +\f{n}{\al q} \int_{\rn} |U(\tau, y)|^q dy+
	 e^{(1-\f{2}{\al})\tau }\dpr{(-\De_y)(-\De_y e^{-\f{2\tau}{\al}} +1)^{-1} U}{|U|^{q-2}U}dy  \leq 0. 
\end{align*}
We will show in Lemma \ref{le:10} below that
$$
\dpr{(-\De_y)(-\De_y e^{-\f{2\tau}{\al}} +1)^{-1} U}{|U|^{q-2}U} \geq 0,
$$
whence we conclude the inequality 
$$\p_\tau\int_{\rn} |U(\tau, y)|^q dy +\f{n}{\al} \int_{\rn} |U(\tau, y)|^q dy\leq 0,$$
 and by Gronwall's inequality, 
\begin{equation}
	\label{70}
	\|U(\tau, \cdot)\|_{L^q(\rn)}\leq  e^{-\f{n}{\al q} \tau}\|U_0\|_{L^q(\rn)}, \quad \forall \ \tau >0.
\end{equation}
The estimate \eqref{70} is valid for all $q\in (1,2)$, and the limit $q\to 1^+$ is valid, and hence 
\begin{equation}
	\label{75}
	\|U(\tau, \cdot)\|_{L^1(\rn)}\leq  e^{-\f{n}{\al} \tau}\|U_0\|_{L^1(\rn)},  \quad \forall \ \tau \geq 0.
\end{equation}
Returning to the original variables, we obtain the $L^1(\rn)$ contraction estimate
\begin{equation*}
	\|u(t, \cdot)\|_{L^1(\rn)}\leq  \|u_0\|_{L^1(\rn)},\quad t \geq 0.
\end{equation*}
It remains to establish the following lemma. 
\begin{lemma} \label{le:10} For every $q>1$, 
$$
\dpr{(-\De_y)(-\De_y e^{-\f{2\tau}{\al}} +1)^{-1} U}{|U|^{q-2}U} \geq 0.
$$
\end{lemma}
\smallskip
\noindent
{\bf Remark:} Here, we may have replaced $e^{-\f{2\tau}{\al}}$ with any positive number, but we prefer to state it this way, in view of the applications. 
\begin{proof}
\smallskip
	We have 
	\begin{eqnarray*}
			(-\De_y)(-\De_y e^{-\f{2\tau}{\al}} +1)^{-1}=e^{\f{2\tau}{\al}}\left[Id- (-\De_y e^{-\f{2\tau}{\al}}  +1)^{-1}  \right].
	\end{eqnarray*}
Then,
\begin{align*}
& \dpr{(-\De_y)(-\De_y e^{-\f{2\tau}{\al}}  +1)^{-1} U}{|U|^{q-2}U}\\
& =e^{\f{2\tau}{\al}} \left[\|U\|_{L^q(\rn)}^q - \dpr{(-\De_y e^{-\f{2\tau}{\al}}  +1)^{-1} U} {|U|^{q-2}U} \right].
\end{align*}
Thus, it suffices to show 
\begin{equation}
	\label{85} 
	\dpr{(-\De_y e^{-\f{2\tau}{\al}}  +1)^{-1} U} {|U|^{q-2}U} \leq \|U\|_{L^q(\rn)}^q . 
\end{equation}
	Applying H\"older's inequality 
	\begin{eqnarray*}
		\dpr{(-\De_y e^{-\f{2\tau}{\al}}  +1)^{-1} U}{|U|^{q-2}U} &\leq &  \|(-\De_y e^{-\f{2\tau}{\al}}  +1)^{-1} U\|_{L^q(\rn)} \||U|^{q-2}U\|_{L^{q'}(\rn)}\\
		&\leq & \|(-\De_y e^{-\f{2\tau}{\al}}  +1)^{-1} U\|_{L^q(\rn)} \|U\|_{L^q(\rn)}^{q-1}.
	\end{eqnarray*}
	 Finally, let $K: \hat{K}(\xi)=\f{1}{4\pi^2 |\xi|^2+1}$ be the kernel of $(-\De+1)^{-1}$, which is well-known to be a positive function. Hence, $\|K\|_{L^1(\rn)}=\int K(x) dx=\hat{K}(0)=1$. 
	 Since 
	 $$
	 (-\De_y e^{-\f{2\tau}{\al}}  +1)^{-1} U(y) =e^{ n\tau/\al } \int_{\rn} K(e^{\tau/\al}(y-z)) U(z) dz,
	 $$
	 we have that
	 $$
	 \|(-\De_y e^{-\f{2\tau}{\al}}  +1)^{-1} U\|_{L^q(\rn)} \leq e^{ n\tau/\al } \|K(e^{\tau/\al}\cdot)\|_{L^1(\rn)} \|U\|_{L^q(\rn)}=\|U\|_{L^q(\rn)},
	 $$
	 which implies \eqref{85}. 
\end{proof}
\subsection{$L^p(\rn), 1<p\leq \infty$ bounds}
\smallskip
To begin with, assume $p\in [2, \infty)$. We take the $L^2(\rn)$ dot product with $|U|^{p-2} U$ in  \eqref{30}. We apply the same argument as for the $L^1(\rn)$ bounds (before taking limits $q\to 1^+$). We obtain 
$$
\p_\tau \|U(\tau, \cdot)\|_{L^p(\rn)}^p+ \f{4(p-1)}{p}\int_{\rn} |\La^{\f{\al}{2}} |U|^{\f{p}{2}}|^2 dy+\f{n}{\al}  \int_{\rn} |U(\tau, y)|^pdy\leq 0.
$$
We add $l \|U(\tau, \cdot)\|_{L^p(\rn)}^p$ to both sides, with some large $l$, to be determined. We have 
\begin{align*}
& \p_\tau \|U(\tau, \cdot)\|_{L^p(\rn)}^p+ \f{4(p-1)}{p}\int_{\rn} |\La^{\f{\al}{2}} |U|^{\f{p}{2}}|^2 dy+\left(l+\f{n}{\al}\right)  \int_{\rn} |U(\tau, y)|^p dy\\
& \leq l \|U(\tau, \cdot)\|_{L^p(\rn)}^p\leq \epsilon \|\La^{\f{\al}{2}} |U|^{\f{p}{2}}\|_{L^2(\rn)}^2+ C_{l, \eps} \|U(\tau, \cdot)\|_{L^1(\rn)}^p,
\end{align*}
where in the last estimate, we have applied Nash's estimate \eqref{z75} and Young's inequality. Choosing $\epsilon: \epsilon<\f{2(p-1)}{p}$, we can hide the term $\|\La^{\f{\al}{2}} |U|^{\f{p}{2}}\|_{L^2(\rn)}^2$ and then dispose of it altogether. On the other hand, we apply the bound \eqref{75} for $\|U\|_{L^1(\rn)}$. Finally, we arrive at 
$$
\p_\tau \|U(\tau, \cdot)\|_{L^p(\rn)}^p+\left(l+\f{n}{\al}\right)\|U(\tau, \cdot)\|_{L^p(\rn)}^p  \leq C_l e^{-\f{n p \tau}{\al}}.
$$
Choosing $l: l+\f{n}{\al}>\f{n p}{\al}$ and applying integrating factor (i.e. Gronwall's inequality) leads to 
\begin{align*}
\|U(\tau, \cdot)\|_{L^p(\rn)}^p & \leq  \|U_0\|_{L^p(\rn)}^p e^{-(l+\f{n}{\al}) \tau}+ C_l \|U_0\|_{L^1(\rn)}^p  \int_0^\tau e^{-(l+\f{n}{\al})(\tau-s)}  e^{-\f{pn}{\al} s} ds\\
& \leq C_p e^{-\f{pn}{\al} \tau}. 
\end{align*}
So, $\|U(\tau, \cdot)\|_{L^p(\rn)}\leq C_p^{\f{1}{p}} e^{-\f{n}{\al} \tau}$, which translated to the original variables is exactly \eqref{31}. The remaining case $p\in (1,2)$ follows by interpolation between $p=1$ and $p=2$. 

\smallskip
For $p=\infty$, we apply Lemma \ref{le:iter} to $F=U$, with $g=0$ (we discard the term $\f{n}{\al}\|U(\tau, \cdot)\|_{L^p(\rn)}^p$), $E(\tau)=e^{-\f{n}{\al}\tau}$ and the $L^1(\rn)$ bound \eqref{75}. This yields $\|U(\tau, \cdot)\|_{L^\infty(\rn)}\leq C e^{-\f{n}{\al}\tau}$, which is \eqref{31} for $q=\infty$.

\smallskip
Finally, interpolating the $L^1(\rn)$ estimate \eqref{75} and the $L^\infty(\rn)$ estimate above in the original variables, we obtain \eqref{31} for all $1\leq q\leq\infty$, where $C=C(n,\al)>0$ is independent of $q$. The proof of Theorem \ref{theo:1} is completed.
\section{Proof of Theorem \ref{theo:39}}
\smallskip
Before we start with the analysis of \eqref{32}, let us state that the existence of local solutions for $u$ is never an issue; see \cite[Section 2.1]{PS2} for some details. In fact, the solution $u$ is global in time due to the parabolic nature of the problem. Without further analysis, however, we cannot determine the long-time behavior of the perturbation $u-w^R$. This is what we aim to study.

\smallskip
We start by splitting the solution of \eqref{32} into three components. More specifically, $w$, which is the solution of \eqref{90} with Riemann data $w_0=w^R_0$, see \eqref{step:10} (for $\al=2$, this is nothing but \eqref{b:10}). Note that the existence, uniqueness, and estimates of $w$ are discussed in the paragraph containing \eqref{97}.  Then let $v:\rone_+\times \rone \to \rone$, which solves 
\begin{equation}
	\label{190} 
	\begin{cases}
		v_t+\La^\al v+ v v_x +(w v)_x - \p_{x}^2(1-\p_{x}^2)^{-1}(w+v)=0\\
		v(0,x)=0
	\end{cases}
\end{equation}
and finally, $z=u-v-w$, which solves
\begin{equation}
	\label{200} 
	\begin{cases}
		z_t+\La^\al z- \De(-\De+1)^{-1}(z)+\div(z^2/2+w z+v z)=0, t>0, x\in \rn \\
		z(0,x)=u_0(x)-w_0\in L^1(\rn)\cap L^\infty(\rn).
	\end{cases}
\end{equation} 
Here, we write $w(t, x) = w(t, x_1)$, $v(t, x) = v(t, x_1)$ for $x = (x_1, x') \in \rone \times \mathbb{R}^{n-1}$, and
\begin{align*}
& \div(z^2/2+w z+v z)  = \div(z^2/2+w z+v z, \ldots, z^2/2+w z+v z) \\
& = z(t, x)\sum_{i=1}^n z_{x_i}(t, x) + \big(w(t, x_1) + v(t, x_1)\big) \sum_{i=1}^n z_{x_i}(t, x) + \big(w'(t, x_1) +v'(t, x_1)\big) z(t, x), 
\end{align*}
for $x = (x_1, x') \in \rone \times \mathbb{R}^{n-1}$ and $v', w'$ denote the spatial derivatives of $v$ and $w$ respectively. Recall that we already have the estimates for $w$ from Proposition \ref{prop:HN}, namely \eqref{b:201} and \eqref{b:20}. 
Next, we provide estimates for $v$. 

\smallskip
 For the rest of this section, we stick to the case $\al=2$. 
\subsection{Estimates for $v$}
\begin{proposition} \label{prop:v10}  Let $\al=2$ and $v$ be the unique solution to \eqref{190} and $1\leq p\leq \infty$.  Then, 
\begin{equation} \label{v:20} 
	 \|v(t, \cdot)\|_{L^p(\rone)}\leq C \f{\ln(2+t)}{(1+t)^{\f{1}{2}\left(1-\f{1}{p}\right)} },
\end{equation}
where $C = C(p)>0$.	
\end{proposition}

\begin{proof}
\smallskip
	We start with the estimates for $\|v(t,\cdot)\|_{L^p(\rone)}, p>1$. 
	Take $L^2(\rone)$ dot product in \eqref{190}, with $|v|^{p-2} v, p>1$. Note that 
	\begin{eqnarray*}
		& & 	\dpr{v v_x} {|v|^{p-2} v}=0, \quad  \dpr{- \p_{x}^2(1-\p_x^2)^{-1}v}{|v|^{p-2} v}\geq 0, \\
		& & \dpr{(w v)_x }{|v|^{p-2} v} =\left(1-\f{1}{p}\right) \int_{\rone} w_x(t, x) |v(t, x)|^p dx\geq 0,
	\end{eqnarray*}
as $w_x>0$. 
We have 
\begin{align} \notag
 & \f{1}{p} \p_t \int_{\rone} |v(t,x)|^p dx  +  \f{4(p-1)}{p^2} \int_{\rone} |\p_x[|v|^{\f{p}{2}}]|^2 dx \\ \label{energy-v-1}
 &\leq \left|\dpr{\p_x^2(1-\p_x^2)^{-1}w}{|v|^{p-2}v}\right|
 \leq \|\p_x^2 (1-\p_x^2)^{-1}w(t,\cdot)\|_{L^p(\rone)}
 \|v(t,\cdot)\|_{L^p(\rone)}^{p-1}.
\end{align}
Now, as in the proof of Lemma \ref{le:10}, let $K_1(x)=\frac12e^{-|x|}$, the Green's function of $1-\partial_x^2$. Applying integration by parts, we obtain
$\p_x^2 (1-\p_x^2)^{-1}w =K_1'*w_x$. Then, from Young's inequality for the convolution, we have
$$
\|\p_x^2 (1-\p_x^2)^{-1}w (t,\cdot)\|_{L^1(\rone)}
\leq \|K_1'\|_{L^1(\rone)}\|w_x(t, \cdot)\|_{L^1(\rone)}
=u_+-u_- \quad  0<t\leq1,
$$
where we used the fact that $w_{x} \geq 0$ in the last step. For $t\geq1$, applying \eqref{b:20} with $p=1$ and Young's inequality,
we obtain
$$
\|\p_x^2 (1-\p_x^2)^{-1}w(t, \cdot)\|_{L^1(\rone)}
\leq C(1+t)^{-1}.
$$
Consequently, passing to the limit $p\to1^+$ in the 
energy inequality \eqref{energy-v-1}, we infer
$$
\p_t\|v(t, \cdot)\|_{L^1(\rone)}\leq C(1+t)^{-1}.
$$
As a consequence, $\|v(t, \cdot)\|_{L^1(\rone)}\leq C \ln(2+t)$. 

We now pass to the self-similar variables of Section \ref{sec:3} (with $n=1$, $\al=2$), namely $v(t,x)=V(\tau, y)$, $w(t,x)=W(\tau,y)$, where $e^\tau=1+t$, $y=\f{x}{\sqrt{1+t}}$. Since $\|V(\tau, \cdot)\|_{L^1(\rone)}=e^{-\f{\tau}{2}}\|v(t, \cdot)\|_{L^1(\rone)}$, we obtain 
 \begin{equation}
 	\label{805} 
 	\|V(\tau, \cdot)\|_{L^1(\rone)}\leq C (1+\tau) e^{-\tau/2}.
 \end{equation}
Next, we write \eqref{190} in the self-similar variables. We have 
\begin{equation}
	\label{v:10} 
	V_\tau- V_{yy}-\f{1}{2} y  V_y+e^{\f{\tau}{2}} [(V V_y)+(W V)_y]  -
		\partial_y^2 (1-e^{-\tau}\partial_y^2)^{-1} (W+V)=0.
\end{equation}

\smallskip
We next estimate the regularized forcing in \eqref{v:10}. Let
$t=e^\tau-1$. Using the scaling and the definition of $K_1$, we have
\begin{equation}
\label{v:force}
\begin{split}
&\|\p_y^2(1-e^{-\tau}\p_y^2)^{-1}W(\tau, \cdot)\|_{L^p(\rone)}\\
&\qquad=(1+t)^{1-1/(2p)}
\|(1-\p_x^2)^{-1}w_{xx}(t, \cdot)\|_{L^p(\rone)}
\leq C e^{-\tau/2},\qquad 1\leq p\leq\infty.
\end{split}
\end{equation}
Indeed, for $t\geq1$, applying \eqref{b:20} with $p=1,\infty$
and interpolating, we obtain the bound uniformly in $p$.
For $0<t\leq1$, we use
$$
\|\p_x^2 (1-\p_x^2)^{-1}w(t, \cdot)\|_{L^p(\rone)}
\leq\|K_1'\|_{L^p(\rone)}\|w_x(t, \cdot)\|_{L^1(\rone)}
\leq u_+-u_-.
$$
Since $0\leq\tau\leq\ln2$ in this range, \eqref{v:force} follows.

\smallskip
We would like to estimate $\|V(\tau)\|_{L^p(\rone)}, p>1$. To this end, take dot product of \eqref{v:10} with $|V|^{p-2} V$. We have, after applying Young's inequality, 
 \begin{align*}
& \p_\tau \int_{\rone} |V(\tau, y)|^pdy  +  \f{4(p-1)}{p} \|(|V|^{\f{p}{2}})_y\|_{L^2(\rone)}^2+ \f{1}{2} \int_{\rone} |V(\tau, y)|^pdy\\
& \leq  \epsilon \|V(\tau, \cdot)\|_{L^p(\rone)}^p+  C_\epsilon e^{-p\tau/2}. 
\end{align*}
 But, we may now add $C \|V\|_{L^p(\rone)}^p$ to both sides, with large $C$ to be determined. We have 
\begin{align*}
 & \p_\tau \|V(\tau, \cdot)\|_{L^p(\rone)}^p+  \f{4(p-1)}{p} \|(|V|^{\f{p}{2}})_y\|_{L^2(\rone)}^2+C \|V(\tau, \cdot)\|_{L^p(\rone)}^p\\
 & \leq  C_p e^{-p\tau/2}+ C \|V(\tau, \cdot)\|_{L^p(\rone)}^p.
\end{align*}
 We estimate by \eqref{z75} with $n=1$, $\al=2$ and any $p>2$,
 $$
	 \|V\|_{L^p(\rone)}^p\leq C \|(|V|^{\f{p}{2}})_y\|_{L^2(\rone)}^{\f{2(p-1)}{p+1}} \|V\|_{L^1(\rone)}^{\f{2p}{p+1}}. 
 $$  
 So, after Young's inequality 
 \begin{align*}
 &  \p_\tau \|V(\tau, \cdot)\|_{L^p(\rone)}^p+C \|V(\tau, \cdot)\|_{L^p(\rone)}^p+\f{4(p-1)}{p} \|(|V|^{\f{p}{2}})_y\|_{L^2(\rone)}^2\\
 & \leq \epsilon \|(|V|^{\f{p}{2}})_y\|_{L^2(\rone)}^2+C_\epsilon \|V(\tau, \cdot)\|_{L^1(\rone)}^p + C_p e^{-p\tau/2}.
 \end{align*}
 All in all, for $\epsilon=\f{2(p-1)}{p}$, and taking into account \eqref{805}, we have 
 $$
  \p_\tau \|V(\tau, \cdot)\|_{L^p(\rone)}^p+C \|V(\tau, \cdot)\|_{L^p(\rone)}^p\leq C (1+\tau)^p e^{-p\tau/2}. 
 $$
 By Gronwall's inequality, with $C>p$, and since $V(0)=0$, it follows that
 \begin{equation}
 	\label{z98}
 	 \|V(\tau, \cdot)\|_{L^p(\rone)}^p\leq C e^{-p\tau/2} (1+\tau)^p \quad \text{for \ } \ p >2.
 \end{equation}
 This estimate, \eqref{805}, and an interpolation inequality imply that
 $$
  	 \|V(\tau, \cdot)\|_{L^p(\rone)}^p\leq C e^{-p\tau/2} (1+\tau)^p \quad \text{for \ } \ p \in [1, \infty).
 $$
The constants in \eqref{z98} are not polynomial in $p$, so one cannot pass to the limit $p\to\infty$ there. Instead, note that the energy inequality above reads 
$$
\p_\tau\|V(\tau, \cdot)\|_{L^p(\rone)}^p+\f{4(p-1)}{p}\|(|V|^{\f{p}{2}})_y\|_{L^2(\rone)}^2\leq p\, g(\tau)\|V(\tau, \cdot)\|_{L^p(\rone)}^{p-1},
$$
where, by \eqref{v:force},
 $$
 g(\tau)= g_p(\tau)=\|\p_y^2(1-e^{-\tau}\p_y^2)^{-1}W(\tau, \cdot)\|_{L^p(\rone)}
 \leq C_0e^{-\tau/2},
 $$
 where $C_0>0$ is independent of $p\in[1,\infty]$. 
   
\smallskip
   Since $V(0)=0$ and \eqref{805} holds, Lemma \ref{le:iter}, with $E(\tau)=(1+\tau)e^{-\f{\tau}{2}}$, yields
$$
\|V(\tau, \cdot)\|_{L^\infty(\rone)}\leq C e^{-\tau/2} (1+\tau).
$$
 Translated back in terms of $v$, we obtain the bound 
 $$
 \|v(t, \cdot)\|_{L^p(\rone)}\leq C \f{\ln(2+t)}{(1+t)^{\f{1}{2}\left(1-\f{1}{p}\right)} }, \quad 1\leq p\leq \infty,
 $$
 which is \eqref{v:20}. The proof of the proposition is complete.
\end{proof}
\subsection{Estimates for $z$}
We now turn to the estimate for the last term $z$. 
\begin{proposition} \label{prop:z10}  Let $\al=2$ and $z$ be the unique solution to \eqref{200}. Then, for all $1\leq p\leq \infty$, 
\begin{equation} \label{z:20} 
		\|z(t, \cdot)\|_{L^p(\rn)}\leq C (1+t)^{-\f{n}{2}(1-\f{1}{p})}, \quad \forall \ t >0,
\end{equation}
where $C>0$ depends on $p$ and $\|z(0, \cdot)\|_{L^1(\rn) \cap L^\infty(\rn)}$.
\end{proposition}
\begin{proof} The proof is identical to the proof of Proposition \ref{prop:z11} below, which is valid for $\al\in (1,2]$. It only uses the monotonicity $(w+v)_x\geq 0$, see \eqref{U:15} below (whose derivation applies to $\al=2$ as well), and Lemma \ref{le:iter}.  We then skip the details.
\end{proof}

\subsection{Conclusion of the proof of Theorem \ref{theo:39}}
\smallskip
Set
$$
R(t,x_1)=w(t,x_1)-w^R(t,x_1)+v(t,x_1),
$$
which depends only on $(t,x_1)$. By the definition of $z=u-v-w$, we have the decomposition \eqref{t:05}. By \eqref{b:21} (and the logarithmic bound for $p=1$ in Proposition \ref{prop:HN}) and \eqref{v:20}, 
 \begin{align*}
& \|R(t,\cdot)\|_{L^p(\rone)}\leq \|w(t,\cdot)-w^R(t,\cdot)\|_{L^p(\rone)}+\|v(t,\cdot)\|_{L^p(\rone)} \\& \leq C \f{\ln(2+t)}{ (1+t)^{\f{1}{2}(1-\f{1}{p})}}, \quad 1\leq p\leq \infty, 
\end{align*}
while the bound for $z$ in \eqref{t:10} is nothing but \eqref{z:20}. For $n=1$, the bound for $u-w^R$ follows by the triangle inequality, since $\f{n}{2}(1-\f{1}{p})= \f{1}{2}(1-\f{1}{p})$. Finally, since $\|R(t, \cdot)\|_{L^\infty(\rn)}=\|R(t,\cdot)\|_{L^\infty(\rone)}$, \eqref{t:11} follows from \eqref{t:10} with $p=\infty$, as $\f{n}{2}\geq \f{1}{2}$. This completes the proof of Theorem \ref{theo:39}.

\section{Proof of Theorem \ref{theo:40}: the fractional case  $\al\in (1,2)$}

\smallskip
It turns out that we need additional estimates compared to the case $\alpha=2$.  Recall that the contribution of $w-w^R$ to \eqref{l:10} is controlled by the estimate \eqref{97}, which follows from Theorem \ref{theo:PS}.
\subsection{Preliminaries} Recall that $v$ is the solution to the equation \eqref{190}, and $w$ is the solution to the equation \eqref{90} with initial data $w_0= w^R_0$. Note that the existence, uniqueness, and estimates of $w$ are discussed in the paragraph containing \eqref{97}. In this section, we show that $v$ enjoys the same decay rate as $w-w^R$, for all $p\in (q_c, \infty]$ with $q_c = \frac{1}{\alpha-1}$ defined in \eqref{q-c.def}. The key observation is that the function $U=w+v$ solves the one dimensional version of \eqref{32}, with Riemann data. Indeed, adding \eqref{90} and \eqref{190}, and taking into account $w w_x+v v_x+(w v)_x=U U_x$, we obtain
\begin{equation}
	\label{U:10}
	\begin{cases}
		U_t+\La^\al U+\ca U+U U_x=0, \quad (t,x)\in \rone_+\times \rone, \\
		U(0,x)=w^R_0(x), \quad x \in \rone,
	\end{cases}
\end{equation}
where $w^R_0$ is the Riemann step defined in \eqref{step:10} and
$$
\ca=-\p_x^2(1-\p_x^2)^{-1}.
$$
We shall use the following elementary properties of $\ca$. Recall that $(1-\p_x^2)^{-1}f=K_1*f$, where $K_1(x)=\f{1}{2}e^{-|x|}$, so that
\begin{equation} \label{A:10}
	\ca f=f-K_1*f=-K_1*f''.
\end{equation}
Since $K_1\geq 0$ and $\int_{\rone} K_1 dx=1$, it follows from Young's inequality that 
\begin{equation} \label{A:10-b}
\|\ca f\|_{L^q(\rone)}\leq \|f''\|_{L^q(\rone)}, \quad 1\leq q\leq \infty.
\end{equation}
 Next, let  $\Phi$ be a convex Lipschitz function. Clearly, 
\begin{equation} \label{A:convex} 
 	\Phi(f(x))-\Phi(f(y))\leq \Phi'(f(x))(f(x)-f(y)).
\end{equation}
Multiplying \eqref{A:convex} by $K_1(x-y)$ and integrating
with respect to $y$, using $\|K_1\|_{L^1(\rone)}=1$,
we obtain
$$
\ca[\Phi(f)](x)\leq \Phi'(f(x))\ca f(x).
$$
Integrating this inequality with respect to $x$, using \eqref{A:10},  and
applying Fubini's theorem, we infer
\begin{equation}
	\label{A:20}
	\int_{\rone}\ca f\, \Phi'(f) dx\geq \int_{\rone}\ca[\Phi(f)] dx=0,
\end{equation}
whenever $f, \Phi(f)\in L^1(\rone)$ and $
\Phi'(f)\mathcal Af\in L^1(\mathbb R)$. By using a regularization and then passing the limit, this is nothing but Lemma \ref{le:10} for $\Phi(r)=\f{1}{p}|r|^p$, with $n=1$. In the same way, if $x_*$ is a global maximum point of $f$, then
$$
\ca f(x_*)=\int_{\rone} K_1(x_*-y)(f(x_*)-f(y))dy\geq 0.
$$
 
\smallskip
The last property means that $\ca$, just like $\La^\al$, satisfies the positive maximum principle. In addition, we also note that $\ca c=0$ for constants, 
$$
|\ca\sqrt{1+x^2}|\leq \int_{\rone} K_1(h)|h|dh=1.
$$
Also, as $\ca=I-K_1*$, we have
$$
e^{-t\ca}f=e^{-t}\sum_{k=0}^{\infty}
\frac{t^k}{k!}K_1^{*k}*f,
$$
where $K_1^{*k}$ denotes the $k$-fold convolution
of $K_1$ with itself for $k\geq1$, and
$K_1^{*0}=\delta_0$. In addition, $K_1\geq0$ and $\|K_1\|_{L^1(\mathbb R)}=1$, we have
$$
K_1^{*k}\geq0, \quad \text{and} \quad
\|K_1^{*k}\|_{L^1(\mathbb R)}=1,\quad \forall\  k\geq1.
$$
These properties imply that $e^{-t\mathcal A}$ preserves positivity and is a contraction on $L^p(\mathbb R)$ for every $p\in[1,\infty]$.

\smallskip
In conclusion, the well-posedness theory for bounded data and the comparison principle \cite[Theorem 2.1, Lemma 2.3, Corollary 2.1]{PS2} carry over to \eqref{U:10}, with the same proofs. Indeed, local existence follows from the mild formulation, as $e^{-t(\La^\al+\ca)}=e^{-t\ca}e^{-t\La^\al}$ obeys the same bounds as $e^{-t\La^\al}$, while in the proof of \cite[Lemma 2.3]{PS2}, one only needs $\ca h_\eta\geq 0$ at the first contact point, and to increase the constant in the barrier by $1$. Since the Riemann data is nondecreasing and \eqref{U:10} is translation invariant, we conclude that
\begin{equation}
	\label{U:15}
	u_-\leq U(t,x)\leq u_+ \quad \text{and} \quad U_x(t,x)\geq 0.
\end{equation}
Moreover, $S=U_x$ satisfies $S_t+\La^\al S+\ca S+U S_x+S^2=0$, and the comparison argument in \cite[Section 3, Case 2]{PS2}, applied to $h=S-\f{1}{t-s+\eps}$, yields the Oleinik type bound
\begin{equation}
	\label{U:17}
	U_x(t,x)\leq \f{1}{t}, \quad t>0, \ x\in \rone.
\end{equation}
\subsection{Decay estimates for $U$}  Recall again that $q_c = \frac{1}{\alpha-1}$ defined in \eqref{q-c.def}. We are now ready to state the main result of this section.
\begin{proposition} \label{prop:Uopt} Let $\al\in (1,2)$ and $p\in (q_c, \infty]$. Then, the solution $U$ of \eqref{U:10} satisfies
	\begin{equation}
		\label{U:20}
		\|U(t,\cdot)-w^R(t,\cdot)\|_{L^p(\rone)}\leq C_p (1+t)^{-\f{\al-1-\f{1}{p}}{\al}} \left[1+\ln(2+t)\right], \quad t\geq 0.
	\end{equation}
	As a consequence, the solution $v$ of \eqref{190} obeys the same decay rate as $w-w^R$, namely
	\begin{equation}
		\label{U:30}
		\|v(t,\cdot)\|_{L^p(\rone)}\leq C_p (1+t)^{-\f{\al-1-\f{1}{p}}{\al}} \left[1+\ln(2+t)\right], \quad t\geq 0.
	\end{equation}
	Here $C_p=C(\al, p, u_-, u_+)>0$.
\end{proposition}
\begin{proof} Let $\psi$ be the solution of the viscous Burgers problem \eqref{b:10} and $\bar{\psi}(t,x)=\psi(t+1,x)$. By Proposition \ref{prop:HN} and \cite[Corollary 2.2]{PS2}, $\bar{\psi}_x>0$, $u_-<\bar{\psi}<u_+$,
\begin{equation} \label{U:35}
\begin{split}
& \|\bar{\psi}_{xx}(t,\cdot)\|_{L^q(\rone)}\leq C (1+t)^{-\f{3}{2}+\f{1}{2q}}, \ 1\leq q\leq \infty;  \\
& \|\bar{\psi}(t,\cdot)-w^R(t,\cdot)\|_{L^q(\rone)}\leq C (1+t)^{-\f{1}{2}\left(1-\f{1}{q}\right)}, \ 1<q\leq \infty,
\end{split}
\end{equation}
	and
	$$
	\bar{\psi}(0,\cdot)-w^R_0\in L^1(\rone)\cap L^\infty(\rone).
	$$
	Set $Z=U-\bar{\psi}$. Subtracting the equations for $U$ and $\bar{\psi}$ and taking into account
	$$
	U U_x-\bar{\psi}\bar{\psi}_x=\left(\bar{\psi} Z+\f{1}{2} Z^2\right)_x,
	$$
	we obtain
	\begin{equation}
		\label{U:40}
		Z_t+\La^\al Z+\ca Z+\left(\bar{\psi} Z+\f{1}{2} Z^2\right)_x=G, \ \ \ G=-\left(\La^\al\bar{\psi}+\bar{\psi}_{xx}\right)-\ca\bar{\psi},
	\end{equation}
	with
	$$
	Z(0,\cdot)=w^R_0-\bar{\psi}(0,\cdot)\in L^1(\rone)\cap L^\infty(\rone).
	$$
	Comparing with \cite[(1.11)]{PS2}, we see that the only differences are the extra (dissipative) term $\ca Z$ on the left-hand side, and the extra term $-\ca\bar{\psi}$ in the residual $G$.
\subsubsection{Residual estimates}  Denote $F=-\left(\La^\al\bar{\psi}+\bar{\psi}_{xx}\right)$, which is the residual in \cite{PS2}. By \cite[Lemmas 2.8 and 2.9]{PS2}, $\|F(t,\cdot)\|_{L^{q_c,\infty}(\rone)}\leq C(1+t)^{-1}$ and $\|F(t,\cdot)\|_{L^1(\rone)}\leq C(1+t)^{1-\al}$. On the other hand, by \eqref{A:10-b}, the embedding $L^{q_c}(\rone)\hookrightarrow L^{q_c,\infty}(\rone)$ and \eqref{U:35},
	\begin{eqnarray*}
		& & \|\ca\bar{\psi}(t,\cdot)\|_{L^{q_c,\infty}(\rone)}\leq C\|\bar{\psi}_{xx}(t,\cdot)\|_{L^{q_c}(\rone)}\leq C(1+t)^{-\f{4-\al}{2}}\leq C(1+t)^{-1}, \\
		& & \|\ca\bar{\psi}(t,\cdot)\|_{L^1(\rone)}\leq \|\bar{\psi}_{xx}(t,\cdot)\|_{L^1(\rone)}\leq C(1+t)^{-1}\leq C(1+t)^{1-\al}.
	\end{eqnarray*}
	All in all,
	\begin{equation}
		\label{U:50}
		\|G(t,\cdot)\|_{L^{q_c,\infty}(\rone)}\leq C(1+t)^{-1} \quad \text{and} \quad  \|G(t,\cdot)\|_{L^1(\rone)}\leq C(1+t)^{1-\al}, \quad t >0.
	\end{equation}
\subsubsection{$L^1(\rone)$ and weak critical bounds.}  Test \eqref{U:40} with (a smooth approximation of) $sgn(Z)$. The dissipation terms are non-negative, by the fractional Kato inequality (see the proof of \cite[Lemma 2.10]{PS2}) and by \eqref{A:20} (with a smooth regularization of $\Phi(r)=|r|$ and passing the limmit), while the flux terms integrate to zero, see \cite[Lemma 2.10]{PS2}. By \eqref{U:50},
	\begin{equation}
		\label{U:55}
		\|Z(t,\cdot)\|_{L^1(\rone)}\leq \|Z(0,\cdot)\|_{L^1(\rone)}+C\int_0^t (1+s)^{1-\al} ds\leq C(1+t)^{2-\al}.
	\end{equation}
	Next, for $k>0$, let $\Phi_k(r)=(|r|-k)_+$ and $Y_k(t)=\int_{\rone}\Phi_k(Z(t,x)) dx$. Testing \eqref{U:40} with $\Phi_k'(Z)$, we have 
	$$\int \La^\al Z\, \Phi_k'(Z) dx\geq 0 \quad \text{and} \quad
	\int \ca Z\, \Phi_k'(Z) dx\geq 0
	$$
	by \eqref{A:20}, while $\int (Z^2)_x \Phi_k'(Z) dx=0$ and
	$$
	\int_{\rone} (\bar{\psi} Z)_x \Phi_k'(Z) dx=k\int_{\{|Z|>k\}} \bar{\psi}_x dx\geq 0.
	$$
	Thus, the truncation inequality \cite[Lemma 2.11]{PS2} holds,
	$$
	Y_k(t)\leq Y_k(t_0)+\int_{t_0}^t \int_{\{|Z(s,\cdot)|>k\}} |G(s,x)| dx ds, \quad 0\leq t_0\leq t.
	$$
	Since, by \eqref{lor:10}, \eqref{U:55} and $|Z|\leq u_+-u_-$,
	$$
	\sup_{s\leq T}\|Z(s,\cdot)\|_{L^{q_c,\infty}(\rone)}\leq \sup_{s\leq T}\|Z(s,\cdot)\|_{L^1(\rone)}^{\f{1}{q_c}}\|Z(s,\cdot)\|_{L^\infty(\rone)}^{1-\f{1}{q_c}}<\infty,
	$$
	the argument of \cite[Lemma 2.12]{PS2}, together with \eqref{U:50}, applies verbatim and yields
	\begin{equation}
		\label{U:60}
		\|Z(t,\cdot)\|_{L^{q_c,\infty}(\rone)}\leq C\left(\|Z(0,\cdot)\|_{L^{q_c,\infty}(\rone)}+\ln(1+t)\right)\leq C\left(1+\ln(1+t)\right).
	\end{equation}
\subsubsection{ Scaled variables.} Following the scaling invariance $Z\to \la^{\al-1}Z(\la^\al t, \la x)$ of the Burgers part of \eqref{U:40}, we introduce
	\begin{equation}
		\label{U:62}
		Z(t,x)=(1+t)^{-\f{\al-1}{\al}}\cz(\tau, y), \quad \text{where} \ \ \ \tau=\ln(1+t) \ \text{and} \ y=\f{x}{(1+t)^{\f{1}{\al}}}.
	\end{equation}
	Clearly,
	$$
	\|Z(t,\cdot)\|_{L^p(\rone)}=(1+t)^{-\f{\al-1-\f{1}{p}}{\al}}\|\cz(\tau,\cdot)\|_{L^p(\rone)},
	$$
	while the weak critical norm is invariant, $\|Z(t,\cdot)\|_{L^{q_c,\infty}(\rone)}=\|\cz(\tau,\cdot)\|_{L^{q_c,\infty}(\rone)}$. Thus, the optimal decay rate in \eqref{U:20} simply means that $\cz$ stays bounded in $L^p(\rone)$, up to a logarithmic factor. More precisely, it suffices to show that for $p\in (q_c,\infty]$,
	\begin{equation}
		\label{U:65}
		\|\cz(\tau,\cdot)\|_{L^p(\rone)}\leq C_p(1+\tau),
	\end{equation}
	while \eqref{U:60} reads $\|\cz(\tau,\cdot)\|_{L^{q_c,\infty}(\rone)}\leq C(1+\tau)$. A direct computation (as in \eqref{scaled-variable} in Section \ref{sec:3}), using $\f{\al-1}{\al}+\f{1}{\al}=1$, shows that \eqref{U:40} becomes
	\begin{equation}
		\label{U:67}
		\cz_\tau+\La^\al\cz+e^\tau\ca_\tau\cz-\f{\al-1}{\al}\cz-\f{1}{\al}y\cz_y+e^{\tau\left(1-\f{1}{\al}\right)}(\tilde{\psi}\cz)_y+\f{1}{2}(\cz^2)_y=\mathcal{G},
	\end{equation}
	where $\tilde{\psi}(\tau,y)=\bar{\psi}(t,x)$, $\ca_\tau=-e^{-\f{2\tau}{\al}}\p_y^2(1-e^{-\f{2\tau}{\al}}\p_y^2)^{-1}$ and $\mathcal{G}(\tau,y)=e^{\left(2-\f{1}{\al}\right)\tau}G(t,x)$. Note that the quadratic term is invariant under the scaling, and that by \eqref{U:50},
	\begin{equation}
		\label{U:68}
		\|\mathcal{G}(\tau,\cdot)\|_{L^{q_c,\infty}(\rone)}=e^{\tau}\|G(t,\cdot)\|_{L^{q_c,\infty}(\rone)}\leq C.
	\end{equation}

\subsubsection{$L^p(\rone)$ bounds, $q_c<p<\infty$.}
\smallskip
Take dot product of \eqref{U:67} with $|\cz|^{p-2}\cz$. By \eqref{79}, we get $\dpr{\La^\al\cz}{|\cz|^{p-2}\cz}\geq \f{4(p-1)}{p^2}D$, where $D=\|\La^{\f{\al}{2}}|\cz|^{\f{p}{2}}\|_{L^2(\rone)}^2$. By Lemma \ref{le:10}, $\dpr{\ca_\tau\cz}{|\cz|^{p-2}\cz}\geq 0$. Also, $\dpr{(\cz^2)_y}{|\cz|^{p-2}\cz}=0$, while
	$$
	\dpr{(\tilde{\psi}\cz)_y}{|\cz|^{p-2}\cz}=\left(1-\f{1}{p}\right)\int_{\rone}\tilde{\psi}_y|\cz|^p dy\geq 0\ \ \text{and}\ \ -\f{1}{\al}\dpr{y\cz_y}{|\cz|^{p-2}\cz}=\f{1}{\al p}\|\cz\|_{L^p(\rone)}^p.
	$$
	Thus, with $Y(\tau)=\|\cz(\tau, \cdot)\|_{L^p(\rone)}^p$ and $\ga_p=\f{\al-1-\f{1}{p}}{\al}>0$,
	$$
	\p_\tau Y+\f{4(p-1)}{p}D\leq p\ga_p Y+p\left|\int_{\rone}\mathcal{G}|\cz|^{p-2}\cz\, dy\right|.
	$$
	Note that the linear term $p\ga_p Y$ comes with a bad sign. We control it, together with the forcing term, by the interpolation inequalities \cite[Lemma 2.7]{PS2}, which hold for any function in $f \in L^{q_c,\infty}(\rone)$ with $
\Lambda^{\alpha/2}|f|^{p/2}\in L^2(\rone)$. By \cite[Eqn (2.24)]{PS2}, with $\la=p\ga_p$, and by \cite[Eqn (2.25)]{PS2}, together with \eqref{U:68} and $\|\cz\|_{L^{q_c,\infty}(\rone)}\leq C(1+\tau)$,
	$$
	p\ga_p Y+p\left|\int_{\rone}\mathcal{G}|\cz|^{p-2}\cz\, dy\right|\leq \f{2(p-1)}{p}D+C_p(1+\tau)^p,
	$$
	where we have used $\f{pq_c-1}{q_c+1}<p$. Hence, $\p_\tau Y+\f{2(p-1)}{p}D\leq C_p(1+\tau)^p$. On the other hand, by \cite[Eqn (2.23)]{PS2},
	$$
	Y(\tau)\leq C_p D^{\f{p-q_c}{p+1}}\|\cz(\tau, \cdot)\|_{L^{q_c,\infty}(\rone)}^{\f{p(q_c+1)}{p+1}}\leq C_p D^{\f{p-q_c}{p+1}}(1+\tau)^{\f{p(q_c+1)}{p+1}},
	$$
	so that $D\geq c_p Y^r(1+\tau)^{-\f{p(q_c+1)}{p-q_c}}$, with $r=\f{p+1}{p-q_c}>1$. All in all,
	$$
	\p_\tau Y(\tau)\leq C_p(1+\tau)^p-c_p Y^r(1+\tau)^{-\f{p(q_c+1)}{p-q_c}}.
	$$
	Since $pr-\f{p(q_c+1)}{p-q_c}=p$, the function $K(1+\tau)^p$ is a supersolution of this differential inequality, provided $c_pK^r\geq C_p$. Choosing in addition $K\geq Y(0)=\|Z(0,\cdot)\|_{L^p(\rone)}^p$, the comparison for ordinary differential inequalities yields $Y(\tau)\leq K(1+\tau)^p$, which is \eqref{U:65}.
\subsubsection{ $L^\infty(\rone)$ bounds.} By \eqref{U:17} and $\bar{\psi}_x\geq 0$, we have $Z_x\leq \f{1}{t}$. In the variables \eqref{U:62}, $Z_x=e^{-\tau}\cz_y$, so that $\cz_y\leq \f{1+t}{t}\leq 2$ for $t\geq 1$. Now, let $\cz(\tau,y_0)=a>0$. Then, $\cz(\tau,y)>\f{a}{2}$ for $y\in (y_0-\f{a}{4}, y_0)$, whence
$$
\|\cz(\tau,\cdot)\|_{L^{q_c,\infty}(\rone)}^{q_c}\geq \left(\f{a}{2}\right)^{q_c}\f{a}{4}, \quad \tau \geq \ln 2.
$$
	Negative values are treated in the same way, on the interval $(y_0, y_0+\f{|a|}{4})$. By \eqref{U:60}, for $t\geq 1$,
	$$
	\|\cz(\tau,\cdot)\|_{L^\infty(\rone)}\leq C\|\cz(\tau,\cdot)\|_{L^{q_c,\infty}(\rone)}^{\f{q_c}{q_c+1}}\leq C(1+\tau)^{\f{1}{\al}}.
	$$ 
For $t \in (0,1]$, we simply use $|Z|\leq u_+-u_-$, see \eqref{U:15}. Thus, \eqref{U:65} holds for $p=\infty$ as well. Translating back to $Z$, we obtain
	\begin{equation}
		\label{U:80}
		\|Z(t,\cdot)\|_{L^p(\rone)}\leq C_p (1+t)^{-\f{\al-1-\f{1}{p}}{\al}}\left[1+\ln(2+t)\right], \quad q_c<p\leq \infty.
	\end{equation}
\subsubsection{Conclusion.}
\smallskip
By the triangle inequality, \eqref{U:80} and \eqref{U:35},
\begin{align*}
\|U(t,\cdot)-w^R(t,\cdot)\|_{L^p(\rone)}& \leq \|Z(t,\cdot)\|_{L^p(\rone)}+\|\bar{\psi}(t,\cdot)-w^R(t,\cdot)\|_{L^p(\rone)}\\
& \leq C_p (1+t)^{-\f{\al-1-\f{1}{p}}{\al}}\left[1+\ln(2+t)\right],
\end{align*}
since
	$$
	\f{1}{2}\left(1-\f{1}{p}\right)-\f{\al-1-\f{1}{p}}{\al}=\f{(2-\al)\left(1+\f{1}{p}\right)}{2\al}>0.
	$$
	This is \eqref{U:20}. Finally,
	$$
	v=U-w=(U-w^R)-(w-w^R),
	$$
	whence \eqref{U:30} follows from \eqref{U:20} and \eqref{97}.

\smallskip
We note that the energy and truncation computations above are justified as in \cite{PS2}, by means of the approximation procedure of \cite[Lemma 2.2]{PS2}.
\end{proof}
\subsection{Estimates for $z$} Note again that we write $x= (x_1, x') \in \rone \times \mathbb{R}^{n-1}$.  Due to the monotonicity property \eqref{U:15}, the estimates for $z$ are in fact simpler than the ones in Proposition \ref{prop:z10}.
\begin{proposition}\label{prop:z11} Let $\al\in (1,2]$, $n\geq 1$ and $z$ be the unique solution to \eqref{200}, where
	$$
	z(0,x)=u_0(x)-w^R_0(x_1)\in L^1(\rn)\cap L^\infty(\rn).
	$$
	Then, for all $1\leq p\leq \infty$,
	\begin{equation}
		\label{970}
		\|z(t,\cdot)\|_{L^p(\rn)}\leq C (1+t)^{-\f{n}{\al}\left(1-\f{1}{p}\right)},
	\end{equation}
	where $C>0$ depends on $n, \al$ and $\|z(0,\cdot)\|_{L^1(\rn)\cap L^\infty(\rn)}$.
\end{proposition}
\begin{proof}
\smallskip
	Recall that $w+v=U(t,x_1)$, where $U$ is the solution of \eqref{U:10}, so that \eqref{200} reads
	$$
	z_t+\La^\al z-\De(-\De+1)^{-1} z+\div\left(\left(\f{z^2}{2}+U z\right)\vec{1}\right)=0, \quad \vec{1}=(1, \ldots, 1).
	$$
	Take dot product with $|z|^{p-2} z$, $p>1$. By \eqref{79},
	$$
	\dpr{\La^\al z}{|z|^{p-2} z}\geq \f{4(p-1)}{p^2}\|\La^{\f{\al}{2}}|z|^{\f{p}{2}}\|_{L^2(\rn)}^2.
	$$
	By Lemma \ref{le:10} (see the Remark following it), $\dpr{-\De(-\De+1)^{-1} z}{|z|^{p-2} z}\geq 0$. Also,  
	$$
	\dpr{\div(z^2\vec{1})}{|z|^{p-2} z}=0
	$$ 
	Finally, since $U$ depends only on $(t,x_1)$, integration by parts yields
\begin{align*}
\dpr{\div(U z\vec{1})}{|z|^{p-2} z}& =\int_{\rn} U_{x_1}|z|^p dx+\f{1}{p}\sum_{i=1}^n\int_{\rn} U \p_{x_i}|z|^p dx\\
& =\left(1-\f{1}{p}\right)\int_{\rn} U_{x_1}|z|^p dx\geq 0,
\end{align*}
	where we have used $U_{x_1}\geq 0$, see \eqref{U:15}. It follows that
	\begin{equation}
		\label{z:600}
		\f{1}{p}\f{d}{dt}\|z(t,\cdot)\|_{L^p(\rn)}^p+\f{4(p-1)}{p^2}\left\|\La^{\f{\al}{2}}|z|^{\f{p}{2}}\right\|_{L^2(\rn)}^2\leq 0.
	\end{equation}
	Letting $p\to 1^+$ in \eqref{z:600}, we obtain the $L^1(\rn)$ contractivity $\|z(t,\cdot)\|_{L^1(\rn)}\leq \|z(0,\cdot)\|_{L^1(\rn)}$.

\smallskip
	Next, we pass to the self-similar variables \eqref{scaled-variable}, $z(t,x)=Z(\tau, y)$, and denote $\tilde{U}(\tau, y_1)=U(t,x_1)$. The equation for $Z$ reads 
\begin{equation}\label{z:610}
\begin{split}
Z_\tau  & +\La^\al Z- \f{1}{\al} y\cdot \nabla_y Z + e^{\tau(1-\f{2}{\al}) }(-\De_y)(-\De_y e^{-\f{2\tau}{\al}} +1)^{-1} Z \\
& \qquad +e^{\tau(1-\f{1}{\al}) } \div\left(\left(\f{Z^2}{2}+\tilde{U} Z\right)\vec{1}\right)=0.
\end{split}
\end{equation} Exactly as above, $\dpr{\div(Z^2\vec{1})}{|Z|^{p-2}Z}=0$, while
	$$
	\dpr{\div(\tilde{U}Z\vec{1})}{|Z|^{p-2}Z}=\left(1-\f{1}{p}\right)\int_{\rn}\tilde{U}_{y_1}|Z|^p dy\geq 0,
	$$
	whence, by \eqref{z:610}, we obtain
	$$
	\p_\tau\|Z(\tau, \cdot)\|_{L^p(\rn)}^p+\f{4(p-1)}{p}\int_{\rn}|\La^{\f{\al}{2}}|Z|^{\f{p}{2}}|^2 dy+\f{n}{\al}\int_{\rn}|Z(\tau, y)|^p dy\leq 0.
	$$
	In addition, the $L^1(\rn)$ contractivity of $z$ translates to
$$
\|Z(\tau, \cdot)\|_{L^1(\rn)}=e^{-\f{n\tau}{\al}}\|z(t, \cdot)\|_{L^1(\rn)}\leq e^{-\f{n\tau}{\al}}\|z(0)\|_{L^1(\rn)},
$$
which is the analog of \eqref{75}. These are exactly the two ingredients in the proof of the $L^p(\rn)$ bounds in Section \ref{sec:3}. The argument there yields $\|Z(\tau,\cdot)\|_{L^p(\rn)}\leq C e^{-\f{n\tau}{\al}}$, for $1\leq p<\infty$, while Lemma \ref{le:iter} (with $g=0$ and $E(\tau)=e^{-\f{n\tau}{\al}}$) gives the case $p=\infty$. Since
	$$
	\|z(t, \cdot)\|_{L^p(\rn)}=(1+t)^{\f{n}{\al p}}\|Z(\tau, \cdot)\|_{L^p(\rn)},
	$$
	this is \eqref{970}.
\end{proof}

\subsection{Conclusion of the proof of Theorem \ref{theo:40}} The case $\al=2$ is Theorem \ref{theo:39}, so let $\al\in (1,2)$. Set
$$
R(t,x_1)=U(t,x_1)-w^R(t,x_1)=w(t,x_1)-w^R(t,x_1)+v(t,x_1).
$$
Since $z=u-U$, we have the decomposition \eqref{l:05}. Applying Proposition {\color{blue}\ref{prop:Uopt}}, we infer \eqref{l:10} from \eqref{U:20}, while \eqref{l:11} is \eqref{970}. For $n=1$ and $p\in (q_c, \infty]$, the bound for $u-w^R$ follows by the triangle inequality, since
$$
\f{1}{\al}\left(1-\f{1}{p}\right)-\f{\al-1-\f{1}{p}}{\al}=\f{2-\al}{\al}>0.
$$
Finally, $\|R(t,x_1)\|_{L^\infty(\rn)}=\|R(t,\cdot)\|_{L^\infty(\rone)}$ and $\f{n}{\al}>\f{\al-1}{\al}$, whence \eqref{l:12} follows from \eqref{l:10} and \eqref{l:11} with $p=\infty$. This completes the proof of Theorem \ref{theo:40}.

\appendix

\section{Proof of Proposition \ref{moreNash}} \label{Append-Nash} 
By using the scaling $f_\lambda(x)=f(\lambda x)$ in \eqref{1000}, we obtain
$$
-\frac{n}{p}=a\left(\mu-\frac{n}{2}\right)-(1-a)n,
$$
which implies \eqref{z:19}. The condition
$\mu>n(\frac12-\frac1p)$ is equivalent to $a<1$ when $p\geq2$;
for $1<p<2$, the condition $\mu>0$ ensures $a\in(0,1)$. We split the proof of  \eqref{1000} into three cases.

\smallskip
\noindent\emph{Case 1: $2\leq p \leq \infty$.}
Let $\varphi\in C_c^\infty(\rn)$ be fixed satisfying $\varphi=1$ on $B_1$
and $\operatorname{supp}\varphi\subset B_2$. For $R>0$ to be determined, let us denote
$$
\widehat{f_{\mathrm{low}}}(\xi)=\varphi(\xi/R)\hat f(\xi)
\quad \text{and} \quad
\widehat{f_{\mathrm{high}}}(\xi)
=(1-\varphi(\xi/R))\hat f(\xi).
$$
Applying Young's inequality and Fourier inversion, we infer that
$$
\|f_{\mathrm{low}}\|_{L^1(\rn)}\leq C\|f\|_{L^1(\rn)}
\quad \text{and} \quad
\|f_{\mathrm{low}}\|_{L^\infty(\rn)}\leq CR^n\|f\|_{L^1(\rn)}.
$$
Then, by interpolation,  we obtain
\begin{equation}
\label{1010-low}
\|f_{\mathrm{low}}\|_{L^p(\rn)}
\leq CR^{n(1-1/p)}\|f\|_{L^1(\rn)}.
\end{equation}

\smallskip
Now, for $p \in [2, \infty)$, let $p'=p/(p-1)$ and choose $r>2$ such that
$1/p'=1/2+1/r$, so that $1/r=1/2-1/p$.
When $p >0$, by applying the Hausdorff-Young and H\"older inequalities, and using
$1-\varphi(\xi/R)=0$ for $|\xi|\leq R$, we obtain
\begin{align*}
\|f_{\mathrm{high}}\|_{L^p(\rn)}
&\leq C\|(1-\varphi(\cdot/R))\hat f\|_{L^{p'}(\rn)}\leq C\||\xi|^\mu\hat f\|_{L^2(\rn)}
\left(\int_{|\xi|>R}|\xi|^{-\mu r}\,d\xi\right)^{1/r}\\
&\leq CR^{n(1/2-1/p)-\mu}
\|\Lambda^\mu f\|_{L^2(\rn)}.
\end{align*}
Here the integral is finite because $\mu>n(\frac12-\frac1p)$. Not also that when $p=2$, applying Plancherel directly, we obtain the same estimate,
with the factor $R^{-\mu}$. Combining these estimates with
\eqref{1010-low}, we infer
\begin{equation}
\label{1010}
\|f\|_{L^p(\rn)}\leq C\left(
R^{n(1-1/p)}\|f\|_{L^1(\rn)}
+R^{n(1/2-1/p)-\mu}\|\Lambda^\mu f\|_{L^2(\rn)}
\right).
\end{equation}
Note that \eqref{1000}  is immediate when $f=0$. When $f\ne0$, by choosing $R>0$ by
$$
R^{\mu+n/2}=\frac{\|\Lambda^\mu f\|_{L^2(\rn)}}{\|f\|_{L^1(\rn)}}
$$
and substituting this into \eqref{1010}, we obtain \eqref{1000}, with
$a$ as in \eqref{z:19} and $p \in [2, \infty)$. 

\smallskip
We now consider the case $p=\infty$ in \eqref{eq:nash}.
Let $n=1$ and $\mu>1/2$. Using the same Fourier decomposition, we have
\begin{align*}
\|f_{\mathrm{low}}\|_{L^\infty(\rone)}
&\leq CR\|f\|_{L^1(\rone)},\\
\|f_{\mathrm{high}}\|_{L^\infty(\rone)}
&\leq C\left(\int_{|\xi|>R}|\xi|^{-2\mu}\,d\xi\right)^{1/2}
\|\Lambda^\mu f\|_{L^2(\rone)}\leq CR^{1/2-\mu}\|\Lambda^\mu f\|_{L^2(\rone)}.
\end{align*}
Combining these inequalities and choosing
$R^{\mu+1/2}=\|\Lambda^\mu f\|_{L^2(\rone)}/\|f\|_{L^1(\rone)}$,
we obtain
$$
\|f\|_{L^\infty(\rone)}
\leq C\|\Lambda^\mu f\|_{L^2(\rone)}^{\frac{2}{2\mu+1}}
\|f\|_{L^1(\rone)}^{\frac{2\mu-1}{2\mu+1}},
$$
which proves \eqref{eq:nash} for $p=\infty$. 

\smallskip
\noindent\emph{Case 2: $1 \leq p<2$.} Note that the case $p=1$ is immediate. We then consider $p \in (1, 2)$. Using the Case 1 with $p=2$, we have
$$
\|f\|_{L^2(\rn)}\leq
C\|\Lambda^\mu f\|_{L^2(\rn)}^{n/(2\mu+n)}
\|f\|_{L^1(\rn)}^{2\mu/(2\mu+n)},\qquad \mu>0.
$$
Let $\theta=2(1-1/p)\in(0,1)$. Applying H\"older's inequality, we infer
\begin{align*}
\|f\|_{L^p(\rn)}
&\leq\|f\|_{L^1(\rn)}^{1-\theta}
\|f\|_{L^2(\rn)}^\theta\leq C\|\Lambda^\mu f\|_{L^2(\rn)}^{\theta n/(2\mu+n)}
\|f\|_{L^1(\rn)}^{1-\theta n/(2\mu+n)}.
\end{align*}
As $\theta n/(2\mu+n)=a$, the inequality \eqref{1000} is proved.

\end{document}